\documentclass[a4paper]{article}

\usepackage[authoryear]{natbib}
\usepackage[left=3cm,right=3cm,bottom=3cm,top=3cm]{geometry}

\usepackage[utf8]{inputenc} \usepackage[ngerman, english]{babel} \usepackage{csquotes}

\usepackage{emptypage} \usepackage{xcolor}
\usepackage{mdframed}

\usepackage{url}            \usepackage{multicol,multirow,booktabs}       \usepackage{nicematrix} \usepackage{array}          \usepackage{amsfonts}       \usepackage{nicefrac}       \usepackage{microtype}      \usepackage{xcolor}    
\usepackage{subcaption}       

\usepackage{wrapfig} \usepackage{tikz, tikz-cd, pgfplots} \usetikzlibrary{
    fit,
    backgrounds,
    positioning,
    arrows.meta,
    calc
}
\pgfplotsset{compat=1.18}

\usepackage[ruled,linesnumbered]{algorithm2e}


\usepackage{mathtools} \usepackage{amsthm, amssymb} \usepackage{keytheorems} \usepackage{aligned-overset} \usepackage{mathrsfs} 

\usepackage{cancel}

\usepackage{enumitem}  \usepackage[unicode, colorlinks]{hyperref} \hypersetup{
	pdftitle={Lebesgue constant concentration},
	pdfauthor={Felix Benning},
}
\usepackage[draft]{fixme} \fxsetup{theme=color}

\mdfdefinestyle{default}{
    innertopmargin=-3pt,
}

\DeclarePairedDelimiter{\abs}{\lvert}{\rvert} \DeclarePairedDelimiter{\set}{\{}{\}} \DeclarePairedDelimiter{\norm}{\|}{\|} \DeclarePairedDelimiter{\floor}{\lfloor}{\rfloor}

\newcommand*{\ones}{\mathbf{1}}
\NewDocumentCommand{\ind}{s o m}{\IfBooleanTF{#1}
    {\ones_{\set[#2]{#3}}} {\ones_{#3}}           }

\NewDocumentEnvironment{myproof}{o}{
  \pushQED{\qed}\medbreak\noindent \IfNoValueTF{#1}{\textit{Proof.}}{\textit{#1.}}}{\popQED \par\medskip}

\NewDocumentCommand{\opnorm}{sO{}m}{\IfBooleanTF{#1}{\left|\opnormkern\left|\opnormkern\left|
    #3
    \right|\opnormkern\right|\opnormkern\right|
  }{
    \mathopen{#2|\opnormkern #2|\opnormkern #2|}
    #3
    \mathclose{#2|\opnormkern #2|\opnormkern #2|}
  }}
\newcommand{\opnormkern}{\mkern-2.7mu\relax}

\newcommand*{\funSpace}{\mathbb{F}}
\newcommand*{\domain}{\mathbb{X}}
\newcommand*{\real}{\mathbb{R}}
\newcommand*{\field}{\mathbb{K}}
\newcommand*{\nat}{\mathbb{N}}
\newcommand*{\integer}{\mathbb{Z}}
\newcommand*{\complex}{\mathbb{C}}

\newcommand*{\sphere}[1][\dims-1]{\mathbb{S}^{#1}}

\DeclarePairedDelimiterXPP{\ball}[2]{\mathrm{B}}{(}{)}{}{#1, #2}
\newcommand*{\cL}{\mathcal{L}}

 \newcommand*{\linProj}{\mathrm{P}}   \newcommand*{\eval}{\pi}

 \DeclarePairedDelimiterXPP{\lebfun}[3]{\lambda_{#1}}{(}{)}{}{#2; #3}
\DeclarePairedDelimiterXPP{\lebconst}[2]{\Lambda_{#1}}{(}{)}{}{#2}
 \newcommand*{\Gram}{G}

\newcommand*{\lever}{k} \newcommand*{\reprK}{K} 

\newcommand*{\modelSpace}{\Phi}
\newcommand*{\modelSpaceW}{\Psi}
\newcommand*{\model}{\varphi}
\newcommand*{\mBasis}{\phi}
\newcommand*{\mBasisW}{\psi}
\newcommand*{\mBasisVec}{\phi}
\newcommand*{\mBasisVecW}{\psi}

\newcommand*{\weight}{w}

\newcommand*{\domainAxis}{\domain^{\mathrm{axis}}}
\newcommand*{\domainCube}{\domain^{\mathrm{cube}}}
\newcommand*{\muAxis}{\mu^{\mathrm{axis}}}
\newcommand*{\muCube}{\mu^{\mathrm{cube}}}

\newcommand*{\massRemainder}{r_{\mathrm{mass}}}
\newcommand*{\quadraticRemainder}{r}

\newcommand*{\pSym}{\mathsf{P}} \DeclarePairedDelimiterXPP{\prob}[1]{\pSym}{\{}{\}}{}{#1}
\newcommand{\eSym}{\mathsf{E}} \DeclarePairedDelimiterXPP{\E}[1]{\eSym}{[}{]}{}{#1}
\DeclarePairedDelimiterXPP{\KLDiv}[2]{\mathrm{D}}{(}{)}{}{#1 \,\|\, #2}

\DeclarePairedDelimiterXPP{\normal}[1]{\mathcal{N}}{(}{)}{}{#1}
\DeclarePairedDelimiterXPP{\unif}[1]{\mathrm{Unif}}{(}{)}{}{#1}
\DeclarePairedDelimiterXPP{\binomial}[2]{\mathrm{Bin}}{(}{)}{}{#1, #2}
\DeclarePairedDelimiterXPP{\poisson}[1]{\mathrm{Poi}}{(}{)}{}{#1}
\DeclarePairedDelimiterXPP{\bernoulli}[1]{\mathrm{Ber}}{(}{)}{}{#1}
\DeclarePairedDelimiterXPP{\exponential}[1]{\mathrm{Exp}}{(}{)}{}{#1}

\DeclarePairedDelimiterXPP{\subG}[1]{\mathrm{SGauss}}{(}{)}{}{#1}
\DeclarePairedDelimiterXPP{\subExp}[1]{\mathrm{SExp}}{(}{)}{}{#1}
\DeclarePairedDelimiterXPP{\subWeibull}[1]{\mathrm{SWeibull}}{(}{)}{}{#1}

\newcommand*{\varSym}{\mathsf{var}} \DeclarePairedDelimiterXPP{\var}[1]{\varSym}{[}{]}{}{#1}
\newcommand*{\covSym}{\mathsf{cov}} \DeclarePairedDelimiterXPP{\cov}[2]{\covSym}{[}{]}{}{#1, #2}
\newcommand*{\CovSym}{\mathsf{Cov}} \DeclarePairedDelimiterXPP{\Cov}[1]{\CovSym}{[}{]}{}{#1}
\newcommand*{\mSym}{\mathsf{M}} \DeclarePairedDelimiterXPP{\median}[1]{\mSym}{[}{]}{}{#1}

\DeclareMathOperator{\sgn}{sgn}  \DeclareMathOperator{\Span}{span}      \DeclarePairedDelimiterXPP{\scp}[2]{}{\langle}{\rangle}{}{#1, #2} \newcommand{\identity}{\mathbb{I}}
\newcommand{\id}{\mathrm{id}}
 \newcommand*{\conT}{\mathsf{H}}

\renewcommand*{\Re}{\operatorname{Re}}
\renewcommand*{\Im}{\operatorname{Im}}

\newcommand*{\bigO}{\mathcal{O}}
\newcommand*{\smallo}{o}

\newlist{steps}{enumerate}{3}
\setlist[steps]{
    wide=0pt,
}
\setlist[steps,1]{
    label=\textbf{Step~\arabic*:},
    ref={Step~\arabic*},
}
\setlist[steps,2]{
    labelindent=0.75em,
    leftmargin=1.5em,
    label=\emph{Step~\arabic{stepsi}.\arabic*:},
    ref={Step~\arabic{stepsi}.\arabic*},
}
\setlist[steps,3]{
    label=\emph{Step~\arabic{stepsi}.\arabic{stepsii}.\arabic*:},
    ref={Step~\arabic{stepsi}.\arabic{stepsii}.\arabic*},
}

\newlist{casebycase}{enumerate}{3}
\setlist[casebycase]{
    wide=0pt,
}
\setlist[casebycase,1]{
    label=\textbf{Case \arabic*:},
    ref={Case \arabic*},
}
\setlist[casebycase,2]{
    label=\emph{Case \arabic{casebycasei}.\arabic*:},
    ref={Case \arabic{casebycasei}.\arabic*},
}
\setlist[casebycase,3]{
    label=\emph{Case \arabic{casebycasei}.\arabic{casebycaseii}.\arabic*:},
    ref={Case \arabic{casebycasei}.\arabic{casebycaseii}.\arabic*},
}

\newenvironment{talign*}
 {\csname align*\endcsname}
 {\endalign}

\makeatletter
\newcounter{constants}
 \newcommand*{\defConst}[1]{\stepcounter{constants}\edef\const@temp{\arabic{constants}}\hypertarget{const:#1}{}\immediate\write\@auxout{\string\newlabel{const: #1}{{\noexpand\ensuremath{c_{\const@temp}}}{\thepage}{\noexpand\ensuremath{c_{\const@temp}}}{const:#1}{}}}\ensuremath{c_{\const@temp}}}
\makeatother

\makeatletter
\newcommand\newtag[2]{#1\def\@currentlabel{#1}\label{#2}}
\makeatother

\definecolor{primary}{RGB}{0,48,86}

\colorlet{primary10}{primary!10}
\colorlet{primary25}{primary!25}
\colorlet{primary40}{primary!40}
\colorlet{primary55}{primary!55}
\colorlet{primary70}{primary!70}
\colorlet{primary85}{primary!85}

\definecolor{accent}{RGB}{179,182,185}

\definecolor{magenta}{HTML}{D81B66}
\definecolor{red}{HTML}{c71818}
\definecolor{blue}{HTML}{11548f}
\definecolor{yellow}{HTML}{FFC107}
\definecolor{green}{HTML}{04593a}

\newcommand*{\blue}[1]{\textcolor{blue}{#1}}

 \theoremstyle{plain}\newtheorem{prop}{Proposition}[section]
\newtheorem{lemma}[prop]{Lemma}

\newtheorem{theorem}[prop]{Theorem}

\theoremstyle{definition}
\newtheorem{definition}[prop]{Definition}

\newtheorem{remark}[prop]{Remark}

\title{
	Sharp concentration of Lebesgue constants for randomized least squares
}
\author{Felix Benning}

\begin{document}
	\maketitle 

	\begin{abstract}
    The Lebesgue constant controls how much larger the approximation error of linear
projection can be relative to the best approximation error in uniform norm.
We quantify the deviation of the Lebesgue constant of \(L^2(\mu_n)\)-projection
from \(L^2(\mu)\)-projection, where \(\mu_n\) is the empirical
measure of \(n\) samples from a probability measure \(\mu\). The approximation
error of projection with respect to \(\mu_n\) coincides with the approximation
error of randomized regression with evaluation points drawn from \(\mu\),
such that these results quantify the approximation error of randomized
regression relative to that of projection.

The concentration results are nonasymptotic, have explicit constants, apply to real- and
complex-valued model spaces, and allow for weighted regression and weighted sup-norms. The deviations and sample requirements are governed
by the leverage function, the square root of the diagonal of the reproducing
kernel. A matching lower bound shows that this dependence on the model
dimension, sample size, and confidence level is optimal up to absolute
constants. Our lower bound on this absolute constant differs only by a single order
of magnitude from the upper bound, proving our results to be sharp.
 
 	  	\end{abstract}

	\section{Introduction}

Least squares regression approximates an unknown function by a linear
combination of finitely many basis functions. Its accuracy depends both
on how well the resulting model space can approximate the target and on
how much the regression procedure amplifies this approximation error.
This distinction matters even with noiseless observations: a small best
approximation error need not imply a small regression error. With noisy
observations, the same issue governs the approximation component of the
error, separately from the stochastic error due to noise.
Classical approximation theory describes this amplification through the
Lebesgue constant, the operator norm of the projection onto the model
space.

Throughout, \(\domain\) is a nonempty measurable space and \(\funSpace\) is
a linear space of measurable \(\field\)-valued functions on \(\domain\),
where \(\field\in\set{\real,\complex}\).
For a measurable weight \(\weight\colon\domain\to(0,\infty)\),
define \(\norm{f}_\weight=\sup_{x\in\domain}\abs{f(x)}\weight(x)\).
The Lebesgue lemma shows how the Lebesgue constant turns approximation
properties of the model space into error guarantees for a particular projection.

\begin{lemma}[Lebesgue lemma {\citep[e.g.][Prop.~4.1]{devoreConstructiveApproximation1993}}]
    \label{lem: Lebesgue lemma}
Let \(\linProj\colon \funSpace\to \modelSpace\) be a linear projection onto an
\(m\)-dimensional model space \(\modelSpace\subseteq\funSpace\). Then
\begin{equation}
    \label{eq: Lebesgue lemma}    
    \norm{f-\linProj f}_\weight
    \le (1+\opnorm{\linProj}_\weight)
    \inf_{\model\in\modelSpace}\norm{f-\model}_\weight,
    \qquad \forall f\in \funSpace,
\end{equation}
where the operator norm \(\opnorm{\linProj}_\weight \coloneq \sup_{f\in \funSpace,\norm{f}_\weight \le
1}\norm{\linProj f}_\weight\) is the \textbf{(generalized) Lebesgue
constant}.\footnote{
    While the Lebesgue lemma may be formulated for arbitrary norms, the Lebesgue
    constant of least squared regression projections in \(L^2\)-norm
    is infinite under mild assumptions \citep[see][Thm.~2.20]{benningUserfriendlyApproximationTheory2026}. This explains why 
    approximation theory typically focuses on (weighted)-sup norms.
}
\end{lemma}

With fairly mild assumptions about the richness of the function space
\(\funSpace\) it may be shown that this Lebesgue bound is tight in the sense
that adversarial functions \(f\in \funSpace\) may be constructed which achieve this bound up
to arbitrarily small slack \citep[see][Thm.~2.4 and A.11]{benningUserfriendlyApproximationTheory2026}.

For least squares, the projection and its Lebesgue constant depend on
the regression points and weights as well as on the model space. For
observations \((x_i,y_i)\in\domain\times\field\), we take the conditional
mean \(f(x)=\E{y_i\mid x_i=x}\) as the target function and assume
\(f\in\funSpace\). Linearity
of the regression operator allows the decomposition of the total error into the
estimation error---induced by stochastic noise on the function evaluation---and
the approximation error bounded in \eqref{eq: Lebesgue lemma} \citetext{see e.g. \citealp[Cor.~1.5]{benningUserfriendlyApproximationTheory2026} or \citealp[Eq.~(2.2)-(2.5)]{belloniNewAsymptoticTheory2015}}.

A natural way to choose regression points and weights is to approximate
\(L^2(\mu)\)-projection with random sampling. Let \(\mu\) be
the projection measure, let \(\nu\) be a sampling probability measure,
and suppose \(\mu(dx)=\rho(x)\nu(dx)\) with \(\rho>0\). Sampling
\(x_1,\dots,x_n\) independently from \(\nu\) and assigning regression
weights \(\rho(x_i)\) yields the empirical measure
\(\mu_n=n^{-1}\sum_{i=1}^n\rho(x_i)\delta_{x_i}\).
The resulting weighted regression projection \(\linProj_{\mu_n}\) approximates
the \(L^2(\mu)\)-projection \(\linProj_\mu\) and it is natural to expect
the Lebesgue constants to be similar. In this paper we provide tight
concentration results with matching lower bounds that quantify with explicit
constants how close the Lebesgue constant of randomized regression is to that of
the population projection.

\paragraph*{Related work.}
The stability and \(L^2(\mu)\)-accuracy of randomized least squares have
been studied extensively.
\citet{cohenStabilityAccuracyLeast2013} control the empirical Gram
matrix in the unweighted setting, and
\citet{cohenOptimalWeightedLeastsquares2017} develop the weighted
setting and sampling strategies that achieve stability with a sample
size proportional to \(m\log m\). The diagonal of the reproducing
kernel, also known as the reciprocal Christoffel function, plays a
central role in this analysis
\citep{narayanChristoffelFunctionWeighted2016,adcockOptimalSamplingLeastsquares2025}.
We call its square root the leverage function. Although Gram matrix
concentration is also essential for our results, it does not by itself
describe the Lebesgue constant: the latter involves integrating the
absolute value of the projection kernel and taking a supremum over the
evaluation domain.

Related concentration results for Lebesgue constants appear in the
conference paper of \citet[Prop.~8; see Prop.~21 for its
proof]{maranLeastSquaresUniform2025}, where they assume finite domains. They 
independently extended this result to uniform bounds
on general domains in a subsequent preprint \citep[Prop.~9]{maranLeastSquaresUniform2026}
of which we became aware during the final preparation of this work.
For the unregularized projection in the real-valued, unweighted setting,
the bound in their new Proposition~9 still contains an additional factor
\(\log(2m)\) compared with Theorem~\ref{thm: lebesgue constant concentration}.
Our treatment also covers weighted regression, weighted sup-norms and
complex-valued functions, provides explicit constants, and establishes
sharpness through matching lower bounds.

\subsection{The Lebesgue constant and function}

The Lebesgue constant controls approximation error uniformly over the
domain, but the amplification at a fixed point may be smaller. The
Lebesgue function describes this dependence on the evaluation point.
Lebesgue functions are a well known tool in interpolation theory, where
they are typically defined directly in terms of the Lagrange interpolating
polynomial basis \citep[e.g.][(15.2)]{trefethenApproximationTheoryApproximation2019}
and the Lebesgue constant is often defined as the supremum of the Lebesgue function in
place of the operator norm definition we used in Lemma~\ref{lem: Lebesgue lemma}.
Since regression and projection is more general than interpolation, we require a
more general definition. And the Lebesgue function may, like the Lebesgue
constant, be defined more generally using operator norms.
Specifically, the following Lemma proves the pointwise version of the Lebesgue lemma.

\begin{lemma}[Generalized Lebesgue function]
    \label{lem: general Lebesgue function}
    Let \(\linProj\colon\funSpace\to\modelSpace\) be a linear projection.
    Then for any \(f\in \funSpace\) and \(x\in \domain\)
    \[
        \abs{f(x) - \linProj f(x)}\weight(x) \le (1+ \blue{\opnorm{\eval_x\linProj}_\weight \weight(x)}) \inf_{\model\in\modelSpace}\norm{f-\model}_\weight.
    \]
    Here \(\opnorm{T}_\weight = \sup_{f\in\funSpace,\norm{f}_\weight \le 1} \abs{Tf}\)
    for a linear operator \(T\colon \funSpace\to \field\), \(\eval_x g = g(x)\) is the evaluation functional
    and we call \(x\mapsto \blue{\opnorm{\eval_x\linProj}_\weight \weight(x)}\) the \textbf{(generalized) Lebesgue function} of \(\linProj\).
\end{lemma}

Taking the supremum over \(x\in \domain\) in Lemma~\ref{lem: general Lebesgue function}
recovers the Lebesgue Lemma~\ref{lem: Lebesgue lemma} with the help of the following 
lemma, which relates the supremum of the generalized Lebesgue function to
the operator norm of \(\linProj\), which is the generalized Lebesgue constant.

\begin{lemma}
    \label{lem: general Lebesgue function and constant relation}
    \(\opnorm{\linProj}_\weight = \sup_{x\in \domain} \opnorm{\eval_x\linProj}_\weight \weight(x)\).
\end{lemma}

In the following we will specialize the abstract definition of Lebesgue function and constant
to \(L^2(\mu)\)-projections \(\linProj_\mu\colon \funSpace\to \modelSpace\) with \(\modelSpace\subseteq \funSpace\subseteq \cL^2(\mu)\), of which weighted regressions are a special case.
For the population measure \(\mu\), we assume throughout that the seminorm
\(\norm{f}_\mu^2\coloneq\int\abs{f}^2d\mu\) is positive definite on
\(\modelSpace\), that is,
\[
    \norm{\model}_\mu>0
    \qquad\text{for every }\model\in\modelSpace\setminus\set{0}.
\]
Equivalently, the Gram matrix \(\Gram_{ij} = \scp{\mBasis_i}{\mBasis_j}_\mu\) of any basis \((\mBasis_i)_i\) of \(\modelSpace\) is positive
definite and the projection \(\linProj_\mu\) is uniquely defined.
We use the representation of \(\linProj_\mu\)
in terms of the reproducing kernel \(\reprK_\modelSpace^\mu\) of \(\modelSpace\) with respect to the inner product
\(\scp{f}{g}_\mu = \int f\overline{g} d\mu\) on \(L^2(\mu)\) given by
\begin{equation}
    \label{eq: L2 orth proj, reproducing kernel representation}    
    \linProj_\mu f(x) = \int \reprK_\modelSpace^\mu(x,y) f(y) d\mu(y).
\end{equation}
Using an orthonormal basis \(\mBasis_1,\dots,\mBasis_m\) of \(\modelSpace\) with
respect \(\mu\), it is straightforward to verify that the reproducing kernel is
given by
\begin{equation}
    \label{eq: repr. kernel basis representation}    
    \reprK_\modelSpace^\mu(x,y) = \sum_{j=1}^m \mBasis_j(x)\overline{\mBasis_j(y)}.
\end{equation}
This representation then immediately implies \eqref{eq: L2 orth proj, reproducing kernel representation} by linearity of \(\linProj_\mu\).

\begin{definition}[The Lebesgue function and constant of \(L^2(\mu)\) projections]
    \label{def: lebesgue function and constant of L2 projection}
    We define the \textbf{(\(L^2\)-projection) Lebesgue function and constant} as
    \[
        \lebfun{\weight}{\linProj_\mu}{x} \coloneq \weight(x) \int \frac{\abs{\reprK_\modelSpace^\mu(x,y)}}{\weight(y)} d\mu(y)
        \qquad \text{and}\qquad
        \lebconst{\weight}{\linProj_\mu} \coloneq \sup_{x\in \domain} \lebfun{\weight}{\linProj_\mu}{x}.
    \]
\end{definition}

The following proposition shows that the generalized Lebesgue function and constant defined
coincide with the \(L^2(\mu)\)-projection Lebesgue function and constant defined
in Definition~\ref{def: lebesgue function and constant of L2 projection} if the
function space \(\funSpace\) is sufficiently rich. It may be similarly shown, that the
\(L^2(\mu)\)-projection Lebesgue function and constant coincide with the explicit definitions
used in interpolation theory
\citep[e.g.][(15.2)]{trefethenApproximationTheoryApproximation2019} if the
projection considered is in fact an interpolation projection \citep[e.g.][Example C.3,
Thm.~2.9]{benningUserfriendlyApproximationTheory2026}.

\begin{prop}[Definitions of Lebesgue function and constant coincide]
    \label{prop: definitions of Lebesgue function and constant coincide}
    Assume \(\weight\colon \domain \to (0, \infty)\) is a measurable 
    weight function and \(\linProj_\mu\colon \funSpace\to \modelSpace\)
    the \(L^2(\mu)\) projection onto the finite dimensional model space
    \(\modelSpace\subseteq \funSpace \subseteq \cL^2(\mu)\),\footnote{
        We distinguish between the space of square integrable functions \(\cL^2(\mu)\)
        and the space of equivalence classes \(L^2(\mu)\) that does not permit
        pointwise evaluation.
    } then
    \[
        \opnorm{\eval_x\linProj_\mu}_\weight \weight(x)
        \le \lebfun{\weight}{\linProj_\mu}{x}
        \qquad\text{and}\qquad
        \opnorm{\linProj_\mu}_\weight \le \lebconst{\weight}{\linProj_\mu}.
    \]
    The inequalities are equalities if either
    \begin{enumerate}[nosep]
        \item \(\funSpace=\cL^2(\mu)\), or
        \item \(\domain\) is a topological space, \(\modelSpace\subseteq C(\domain; \field) \cap \cL^2(\mu) \subseteq \funSpace\) and \(\weight\) is continuous.
    \end{enumerate}
\end{prop}

Since the operator norm is defined as a supremum over functions \(f\in \funSpace\), the
general Lebesgue function and constant are sensitive to the choice of \(\funSpace\).
However, for reasonable selections of \(\funSpace\), the general Lebesgue function and
constant coincide with their explicit definitions in Definition~\ref{def:
lebesgue function and constant of L2 projection}.

\subsection{The leverage function}

Before studying concentration, we introduce the leverage function as a
simple way to bound the Lebesgue function and constant
(Proposition~\ref{prop: leverage function bound on L2 projection}). This
bound serves as a benchmark for the improvement obtainable through
concentration around the \(L^2(\mu)\)-projection. The leverage function
also governs concentration itself: its maximum weighted value controls
the sample requirements and deviation bounds for both Gram matrix
concentration (Lemma~\ref{lem: gram concentration}) and concentration of
the Lebesgue function and constant
(Theorem~\ref{thm: lebesgue constant concentration}). We begin with a
variational definition, which relates pointwise model values to the
\(L^2(\mu)\)-norm.

\begin{definition}[Leverage function]
    \label{def: leverage function}
    The \emph{leverage (function)} at \(x\) is
    \[
        \lever_\modelSpace^\mu(x) \coloneq \sup\set{\abs{\model(x)} : \model \in \modelSpace,\, \norm{\model}_\mu \le 1}
        = \opnorm{\eval_x|_\modelSpace}_\mu
        \quad \text{with}\quad \eval_x(f) = f(x).
    \]
    for a weight function \(\weight\colon \domain \to (0,\infty)\),
    the \emph{weighted leverage} is \(\lever_\modelSpace^\mu(x) \weight(x)\), and the
    \emph{maximum weighted leverage} is given by
    \[
        \norm{\lever_\modelSpace^\mu}_\weight
        \coloneq \sup_{x\in \domain} \lever_\modelSpace^\mu(x) \weight(x)
        = \sup_{\model \in \modelSpace, \norm{\model}_\mu \neq 0} \frac{\norm{\model}_\weight}{\norm{\model}_\mu}
        = \opnorm{\id|_\modelSpace}_\mu^\weight.
    \]
\end{definition}
The name is motivated by the sharp perturbation bound
\begin{equation}
    \label{eq: leverage interpretation}
    \abs{\model(x)-\psi(x)}
    \le \lever_\modelSpace^\mu(x)\norm{\model-\psi}_\mu,
    \qquad \model,\psi\in\modelSpace.
\end{equation}
Thus the leverage function measures the largest change in the model value
at \(x\) per unit change in the model measured in \(\norm{\cdot}_\mu\).
It therefore describes how much leverage this norm has over pointwise values.
The terminology also reflects its connection to statistical
leverage scores \citep[p.~2003]{adcockOptimalSamplingLeastsquares2025}.
While the variational definition motivates this interpretation,
the following kernel representation is often more convenient.

\begin{lemma}[Kernel representation of the leverage function]
    \label{lem: leverage kernel representation}
    The leverage function is the square root of the diagonal of the
    reproducing kernel, that is
    \[
        \lever_\modelSpace^\mu(x)^2
        = \reprK_\modelSpace^\mu(x,x)
        = \sum_{j=1}^m\abs{\mBasis_j(x)}^2,
    \]
    where \(\mBasis_1,\dots,\mBasis_m\) is any \(L^2(\mu)\)-orthonormal
    basis of \(\modelSpace\).
\end{lemma}

\begin{remark}[Leverage in the literature]
    The leverage function appears in the literature with different conventions.
    \citet[Sec.~1.3]{cohenOptimalWeightedLeastsquares2017} denote its square
    by the unnamed function \(k_m\), while \citet{narayanChristoffelFunctionWeighted2016} use
    an unnamed \(K\). \citet[Def.~5.3]{adcockOptimalSamplingLeastsquares2025} calls this
    square the \emph{(reciprocal) Christoffel function}.
    \citet[p.~821]{cohenStabilityAccuracyLeast2013} work with its supremum,
    \(K(m)=\sup_{x\in\domain}\lever_\modelSpace^\mu(x)^2\), without assigning
    a separate name to the pointwise function.
    Under their orthonormalization convention,
    \citet[p.~347]{belloniNewAsymptoticTheory2015} denote the unweighted maximum
    \(\sup_{x\in\domain}\lever_\modelSpace^\mu(x)\) by an unnamed quantity
    \(\xi_k\), where \(k\) is the model dimension.
    We use the square root because it more naturally lends itself to the interpretation as
    leverage, cf.~\eqref{eq: leverage interpretation}.
\end{remark}

Since the \(L^2(\mu)\) projection optimizes distance in \(\norm{\cdot}_\mu\),
the leverage measures how much the pointwise error at \(x\) may be amplified in
comparison to this norm. It is therefore natural to expect that the Lebesgue
function and constant can be bounded in terms of the leverage function and its
maximum. This is indeed the case, as stated in the following proposition.

\begin{prop}[Leverage function bound]
    \label{prop: leverage function bound on L2 projection}
    Assume \(m=\dim \modelSpace \ge 1\) and the convention \(0\cdot \infty = 0\).
    Then for measurable \(\weight\colon \domain \to (0,\infty)\) we have
    \[
        \lebfun{\weight}{\linProj_\mu}{x}
        \le \norm{\tfrac1\weight}_\mu\lever_\modelSpace^\mu(x)\weight(x)
        \quad\text{and}\quad
        \lebconst{\weight}{\linProj_\mu}
        \le \norm{\tfrac1\weight}_\mu\norm{\lever_\modelSpace^\mu}_\weight.
    \]
    The Lebesgue constant bound is at best of order \(\sqrt{m}\), that is
    \[
        \norm{\tfrac1\weight}_\mu \norm{\lever_\modelSpace^\mu}_\weight
        \ge \sqrt{m}.
    \]
    \begin{itemize}[nosep]
        \item If the weighted leverage \(\lever^\mu_\modelSpace(x)\weight(x)\) is constant in \(x\), then the above is an equality,
        \item Let \(\nu(dx) \coloneq \frac1{\weight^2(x)}\mu(dx)\). If \(\nu(\domain) = \infty\) or the weighted leverage \(\lever^\mu_\modelSpace(x)\weight(x)\) is not \(\nu\)-almost surely constant in \(x\), then the
        above is a strict inequality
    \end{itemize}
    For continuous kernels \(K^\mu_\modelSpace\) and weights \(\weight\) where the support of \(\nu\) is \(\domain\), the
    inequality is therefore an equality if and only if the weighted leverage is
    constant.
\end{prop}

Lebesgue constants can grow exponentially
\citep[e.g.][Thm.~15.2]{trefethenApproximationTheoryApproximation2019}, such that
a bound of order \(\sqrt{m}\) can already be useful.
Yet there are also examples, where the Lebesgue constant
only grows logarithmically in \(m\), such as Fourier
and Chebyshev regression \citetext{\citealp[Ch.~9 Thm.~2.1]{devoreConstructiveApproximation1993} and \citealp[Thm.~15.3]{trefethenApproximationTheoryApproximation2019}}
or even remains constant, such as splines, wavelets and local polynomials \citep[Ex.~3.8-3.10]{belloniNewAsymptoticTheory2015}.
Curiously, the projections that achieve these logarithmic or
even constant Lebesgue constants also achieve the leverage function bound \(\sqrt{m}\)
\citep[e.g.][Ex.~3.2-3.5]{belloniNewAsymptoticTheory2015}, suggesting
that constant weighted leverage may be a good design heuristic
for choosing projection measures. Since the concentration results
of the Lebesgue function depend on the leverage, constant weighted leverage is
also the regime where the concentration results are strongest.

\section{Lebesgue function and constant concentration}

The examples above motivate transferring the favorable Lebesgue constant of
an \(L^2(\mu)\)-projection to a regression projection based on finitely many
evaluations. Randomized regression replaces integrals with weighted sample
averages. The sampling distribution and regression weights are chosen so
that these averages reproduce the \(\mu\)-inner product in expectation
\citep{cohenOptimalWeightedLeastsquares2017}.

\begin{definition}[Randomized regression]
    \label{def: randomized regression}
    Let \(\mu\) be a measure on \(\domain\), \(\nu\) a sampling probability
    measure, and \(\rho\colon\domain\to(0,\infty)\) a measurable density
    related by
    \[
        \mu(dx)=\rho(x)\nu(dx).
    \]
    Two of these parameters determine the third through this relation.
    Randomized regression samples \(x_1,\dots,x_n\) independently from
    \(\nu\) and applies weighted least squares to the observed values
    \(y_1,\dots,y_n\) with weights \(\omega_i=\rho(x_i)\), by solving
    \[
        \min_{\model\in\modelSpace}
        \frac1n\sum_{i=1}^n\rho(x_i)\abs{\model(x_i)-y_i}^2.
    \]
    The associated \emph{randomized regression projection} that determines
    the approximation error is \(\linProj=\linProj_{\mu_n}\), where
    \begin{equation}
        \label{eq: randomized regression measure}
        \mu_n=\frac1n\sum_{i=1}^n\rho(x_i)\delta_{x_i}.
    \end{equation}
\end{definition}

The leverage bound alone does not capture the logarithmic Lebesgue constants
of the Fourier and Chebyshev examples. The following theorem instead bounds
the difference between the Lebesgue functions and constants of randomized
regression and population projection.

\begin{mdframed}[style=default,nobreak=true]
\begin{theorem}[Lebesgue function and constant concentration]
    \label{thm: lebesgue constant concentration}
    Let \(\linProj_{\mu_n}\) be the randomized regression projection associated
    to the measure \(\mu_n\) from \eqref{eq: randomized regression measure}
    and \(\linProj_\mu\) the corresponding \(L^2(\mu)\) projection to \(\modelSpace\).
    Assume \(m=\dim\modelSpace\ge1\) and let \(\gamma\coloneq \norm{\tfrac{\sqrt{\rho}}\weight}_\infty\). Then we have
    \begin{enumerate}[label=(\roman*), noitemsep]
    \item \textbf{Lebesgue function concentration.}
    Let \(\delta \in (0,1)\) and assume
    \[
        n \ge 9\norm{\lever_\modelSpace^\mu}_{\sqrt{\rho}}^2 \ln(2\tfrac{m+1}\delta)
    \]
    then for every fixed \(x\in
    \domain\), with probability at least \(1-\delta\), the least squares
    minimizer is unique and
    \[
        \abs{\lebfun{\weight}{\linProj_{\mu_n}}{x} - \lebfun{\weight}{\linProj_\mu}{x}}
        \le 3\gamma \norm{\lever_\modelSpace^\mu}_{\sqrt{\rho}}\sqrt{\tfrac{1}{n}\ln(2\tfrac{m+1}\delta)} \lever_\modelSpace^\mu(x)\weight(x).
    \]
    \item \textbf{Lebesgue constant concentration.}
    Let \(\norm{\lever_\modelSpace^\mu}_\weight<\infty\), \(\delta \in (0,1)\), and assume
    \[
        n \ge C_{\field}^2\norm{\lever_\modelSpace^\mu}_{\sqrt{\rho}}^2 \ln(2\tfrac{m+1}\delta)
    \]
    for \(C_\real \coloneq 3+\frac{2}{\sqrt{\ln4}}\approx4.70\) and \(C_\complex \coloneq 3+\frac{4}{\sqrt{\ln4}}\approx6.40\). Then with probability at least \(1-\delta\) the least squares minimizer is unique and
    \[
        \abs{\lebconst{\weight}{\linProj_{\mu_n}} - \lebconst{\weight}{\linProj_\mu}}
        \le C_{\field}\gamma \norm{\lever_\modelSpace^\mu}_{\sqrt{\rho}}\norm{\lever_\modelSpace^\mu}_\weight \sqrt{\tfrac1n\ln(2\tfrac{m+1}{\delta})}.
    \]
\end{enumerate}
\end{theorem}
\end{mdframed}
\begin{remark}[Approximation error bound for regression]
    The concentration bound above may be used to obtain high probability bounds
    on the approximation error of randomized regression. Specifically,
    using the Lebesgue lemma~\ref{lem: Lebesgue lemma}
    \[
        \norm{f-\linProj_{\mu_n} f}_\weight
        \le (1+\lebconst{\weight}{\linProj_\mu} + \text{concentration})\inf_{\model\in\modelSpace}\norm{f-\model}_\weight,
        \qquad \forall f\in \funSpace.
    \]
    In particular, if the Lebesgue constant of the \(L^2(\mu)\) projection is of
    order \(\bigO(\log m)\) for example, it suffices to keep the concentration
    term of the same order.
\end{remark}

\begin{remark}[Tail bounds]
    If you prefer tail bounds to high probability bounds, see \eqref{eq:
    pointwise lebesgue function concentration} and \eqref{eq: uniform leb
    constant concentration} respectively.
\end{remark}
\begin{remark}[Intuition]
    If \(\weight=\sqrt{\rho}\) then \(\gamma=1\). And if the weighted leverage
    \(\lever_\modelSpace^\mu(x)\weight(x)\) is further constant, then we have
    \(\norm{\lever_\modelSpace^\mu}_{\sqrt{\rho}}=\norm{\lever_\modelSpace^\mu}_\weight=\sqrt{m}\).
    Consequently, this implies
    \[
        \abs{\lebconst{\weight}{\linProj_{\mu_n}} - \lebconst{\weight}{\linProj_\mu}}
        \le C_\field m\sqrt{\tfrac1n \ln(2\tfrac{m+1}{\delta})}
        \quad\text{for}
        \quad n \ge C_\field^2 m\ln(2\tfrac{m+1}{\delta}).
    \]
    Consequently, the sample requirement of the bound is of order \(\bigO(m \log(m))\) and the
    deviation bound tends to zero if \(n\) increases faster than \(\bigO(m^2\log(m))\).
    Since the bound on the estimation error due to noise is often of the form \(\sqrt{\frac{m}n}\) the sample requirement
    typically satisfied in practical use cases, where one also wants to decrease this estimation error.
\end{remark}

The Lebesgue constant concentration is sharp. Indeed, in the case of \(\weight = \rho
\equiv 1\), the following theorem shows that the constant
\(C_\field\) cannot be improved below \(\frac{5}{6\sqrt{3}}\approx 0.48\) in the asymptotic
regime \(m\to \infty\). The proof of Theorem~\ref{thm: lebesgue constant concentration} after \eqref{eq: constant C_field,m definition} shows
that \(C_\field\) may be improved to \(3\) asymptotically
as \(m\to\infty\) for both \(\field=\real\) and \(\field=\complex\). The gap between the lower and upper bound in the
asymptotic regime is therefore less than an order of magnitude. 

\begin{theorem}[Sharpness of Lebesgue constant concentration]
    \label{thm: sharpness of lebesgue constant concentration}
    For \(\field \in \set{\real, \complex}\) and every \(\varepsilon\in(0,\frac5{6\sqrt3})\),
    there exist \(M_\varepsilon \ge 2\) and \(C_\varepsilon>0\) such that
    for every integer \(m>M_\varepsilon\) there exist a domain \(\domain\),
    a probability measure \(\mu\) on \(\domain\), and an
    \(m\)-dimensional model space \(\modelSpace\)
    with \(\norm{\lever_\modelSpace^\mu}_\infty = \sqrt{m}\) such that for every
    \(\delta \in (0, \frac14]\) and every integer
    \(n > C_\varepsilon m \ln(2\frac{m+1}{\delta})\),
    with probability at least \(\delta\) the least squares minimizer is unique and
    \[
        \lebconst{1}{\linProj_{\mu_n}}
        -\lebconst{1}{\linProj_{\mu}}
        \ge
        \bigl(\tfrac{5}{6\sqrt3}-\varepsilon\bigr)
        \underbrace{\norm{\lever_\modelSpace^\mu}_\infty^2}_{=m}\sqrt{\tfrac1n\ln\bigl(2\tfrac{m+1}{\delta}\bigr)},
    \]
    where \(\mu_n = \frac1n\sum_{i=1}^n \delta_{x_i}\) and \(x_1,\dots,x_n\) are independent samples from \(\mu\).
\end{theorem}

\begin{remark}[Construction]
    \label{rem: sharpness construction}
    The constants \(M_\varepsilon,C_\varepsilon\) depend only on
    \(\varepsilon\). The domains, measures, and model spaces may be chosen
    independently of \(\varepsilon,n,\delta\). Specifically, the domain and
    model space may be chosen as
    \[
        \domain=\domainAxis\cup\domainCube \subseteq \sqrt{m}\sphere[m-1],
        \qquad
        \modelSpace=\Span_\field\set{x\mapsto x^{(j)}:1\le j\le m},
    \]
    where \(x^{(j)}\) is the \(j\)-th coordinate of \(x\in \real^m\) and
    the domain is constructed using the coordinate axes and the corners of the
    hypercube
    \[
        \domainAxis=\set{\pm\sqrt{m}\,e_j:1\le j\le m}
        \quad\text{and}\quad
        \domainCube=\set{-1,1}^m,
    \]
    with \(e_1,\dots,e_m\) the standard coordinate vectors of
    \(\real^m\).
    The measure \(\mu\) may be chosen as a mixture of uniform measures on the coordinate axes and the
    corners of the hypercube, specifically
    \[
        \mu = \frac16 \muAxis + \frac56 \muCube
        \qquad\text{with}\qquad
        \begin{aligned}[c]
            \muAxis
            &=\unif{\domainAxis}
            \\
            \muCube
            &=\unif{\domainCube}.
        \end{aligned}
    \]
    In that case \(\lever_\modelSpace^\mu(x)=\sqrt{m}\) for all \(x\in \domain\) and therefore \(\norm{\lever_\modelSpace^\mu}_\infty = \sqrt{m}\).
\end{remark}

     \subsection*{Statement of AI use}

AI tools were used to assist with mathematical exploration, proof checking and improving
the English prose. The author takes full responsibility for the content of the
paper.

\section{Proofs}

\subsection{The Lebesgue and leverage functions}

\subsubsection{Proof of Lemma~\ref{lem: general Lebesgue function}: General Lebesgue function bound}

For all \(\model \in \modelSpace\) we have
\begin{align*}
    \abs[\big]{\linProj f(x) - f(x)}\weight(x)
    &\le \underbrace{\abs[\big]{\linProj (f - \model)(x)}}_{\le \opnorm{\eval_x \linProj}_\weight \mathrlap{\norm{f-\model}_\weight}}\weight(x)
    + \underbrace{\abs[\big]{\model(x) - f(x)}\weight(x)}_{\le \norm{\model - f}_\weight}
    \\
    &\le \bigl(\opnorm{\eval_x \linProj}_\weight\weight(x)+1\bigr)\norm{\model - f}_\weight.
\end{align*}
Taking the infimum over \(\model\in \modelSpace\) yields the desired result.

\subsubsection{Proof of Lemma~\ref{lem: general Lebesgue function and constant relation}: Relation between Lebesgue function and constant}

By definition
\begin{align*}
    \opnorm{\linProj}_\weight
    \overset{\text{def.}}= \sup_{\substack{f\in \funSpace\\ \norm{f}_\weight \le 1}} \norm{\linProj f}_\weight
    &= \sup_{\substack{f\in \funSpace\\ \norm{f}_\weight \le 1}} \sup_{x\in \domain} \abs{\linProj f(x)}\weight(x)
    \\
    &= \sup_{x\in \domain} \sup_{\substack{f\in \funSpace\\ \norm{f}_\weight \le 1}} \abs{\linProj f(x)}\weight(x)
    \overset{\text{def.}}= \sup_{x\in \domain} \opnorm{\eval_x \linProj}_\weight\weight(x).
    \qedhere
\end{align*}

\subsubsection{Proof of Prop.~\ref{prop: definitions of Lebesgue function and constant coincide}: Lebesgue function and constant definitions coincide}

If \(\norm{f}_\weight\le 1\), then \(\abs{f(y)}\le 1/\weight(y)\), so
the kernel representation gives
\[
    \abs{\linProj_\mu f(x)}\weight(x)
    \le \weight(x)\int \abs{\reprK_\modelSpace^\mu(x,y)}\abs{f(y)}d\mu(y)
    \le \lebfun{\weight}{\linProj_\mu}{x}.
\]
Taking the supremum over \(\norm{f}_\weight\le 1\) proves the first
inequality. Taking the supremum over \(x\) then proves the second using Lemma~\ref{lem: general Lebesgue function and constant relation}.

For the reverse inequalities, we fix \(x\in\domain\) and essentially
use a sign-like test functions (or more precisely phase function for
\(\field=\complex\)). Specifically, we choose
\[
    f_{x,n}(y)
    \coloneq
    \frac{\overline{\reprK_\modelSpace^\mu(x,y)}}
    {\weight(y)\abs{\reprK_\modelSpace^\mu(x,y)}+1/n},
    \qquad n\in\nat.
\]
As \(n\to \infty\) these functions converge against the sign (or phase) of \(\overline{\reprK_\modelSpace^\mu(x,y)}\) divided by \(\weight(y)\).
Due to \(\abs{f_{x,n}(y)}\le n\abs{\reprK_\modelSpace^\mu(x,y)}\), the basis representation of \(\reprK_\modelSpace^\mu\) \eqref{eq: repr. kernel basis representation}
and \(\modelSpace\subseteq \cL^2(\mu)\) we thus have \(f_{x,n} \in \cL^2(\mu)\). Further
observe that subject to both assumptions we have \(f_{x,n} \in \funSpace\),
since the continuity assumption on \(\modelSpace\) implies
\(\reprK_\modelSpace^\mu\) is continuous
by \eqref{eq: repr. kernel basis representation}
such that \(f_{x,n}\) is also continuous. 
The test functions further satisfy \(\norm{f_{x,n}}_\weight\le 1\).
The kernel representation and monotone convergence thus give
\begin{align*}
    \abs{\linProj_\mu f_{x,n}(x)}\weight(x)
    = \weight(x)\int
    \frac{\abs{\reprK_\modelSpace^\mu(x,y)}^2}
    {\weight(y)\abs{\reprK_\modelSpace^\mu(x,y)}+1/n}d\mu(y)
    \mathrel{\to}
\lebfun{\weight}{\linProj_\mu}{x}.
\end{align*}
By definition of \(\opnorm{\eval_x\linProj_\mu}_\weight = \sup_{\norm{f}_\weight \le 1} \abs{\linProj_\mu f(x)}\) we 
thus have equality of the Lebesgue function definitions.  Lemma~\ref{lem: general
Lebesgue function and constant relation} then yields the equality for the
Lebesgue constant.

\subsubsection{Proof of Lemma~\ref{lem: leverage kernel representation}: Kernel representation of the leverage}

    By the reproducing property of \(\reprK^\mu_\modelSpace\) and Cauchy-Schwarz
\[
    \abs{\model(x)}
    = \abs{\scp{\model}{\reprK^\mu_\modelSpace(\cdot, x)}_\mu}
    \le \sqrt{\reprK^\mu_\modelSpace(x,x)}\norm{\model}_{\mu}.
\]
Taking the supremum over \(\norm{\model}_\mu \le 1\) implies \(\lever_\modelSpace^\mu(x) \le \sqrt{\reprK^\mu_\modelSpace(x,x)}\). 
The choice \(\model^* = K^\mu_\modelSpace(\cdot, x)/{\sqrt{\reprK^\mu_\modelSpace(x,x)}}\in \modelSpace\) proves
equality, where equality in the case \(\reprK(x,x)=0\) follows from non-negativity. The second equality follows from the basis representation of
\(\reprK^\mu_\modelSpace\) in \eqref{eq: repr. kernel basis representation}.

\subsubsection{Proof of Proposition~\ref{prop: leverage function bound on L2 projection}: Leverage function bound on Lebesgue constant}

\begin{steps}
    \item \textbf{Bounds on the Lebesgue function and constant.} 
    If \(\lever_\modelSpace^\mu(x)=0\), then every basis function vanishes at
    \(x\) by Lemma~\ref{lem: leverage kernel representation}. Thus
    \(\reprK_\modelSpace^\mu(x,y)=0\) for every \(y\in\domain\), and
    \(\lebfun{\weight}{\linProj_\mu}{x}=0\). The pointwise bound therefore
    holds at such points, including when \(\norm{\tfrac1\weight}_\mu=\infty\),
    by the convention \(0\cdot\infty=0\). If
    \(\lever_\modelSpace^\mu(x)>0\) and \(\norm{\tfrac1\weight}_\mu=\infty\),
    the right-hand side is infinite, so the bound also holds and the case \(\norm{\tfrac1\weight}_\mu<\infty\) remains.

    For \(f\in\cL^2(\mu)\), write \(c_j=\scp{f}{\mBasis_j}_\mu\) using an
    orthonormal basis \(\mBasis_1, \dots, \mBasis_m\) of \(\modelSpace\) with
    respect to \(\mu\). Cauchy-Schwarz and Bessel's inequality
    give
    \[
        \abs{\linProj_\mu f(x)}
        = \abs[\Big]{\sum_{j=1}^m c_j\mBasis_j(x)}
        \overset{\text{C.S.}}\le \sqrt{\sum_{j=1}^m\abs{c_j}^2}\sqrt{\sum_{j=1}^m\abs{\mBasis_j(x)}^2}
        \overset{\substack{\text{Bessel+}\\\text{Lem.~\ref{lem: leverage kernel representation}}}}\le \norm{f}_\mu\lever_\modelSpace^\mu(x).
    \]
    Due to \(\norm{f}_\mu\le \norm{\frac1\weight}_\mu\norm{f}_\weight\) we then have
    \[
        \lebfun{\weight}{\linProj_\mu}{x}
        \overset{\text{Prop.~\ref{prop: definitions of Lebesgue function and constant coincide}}}= \sup_{\norm{f}_\weight\le 1}\abs{\linProj_\mu f(x)}\weight(x)
        \le \weight(x) \norm{\tfrac1\weight}_\mu \lever_\modelSpace^\mu(x).
    \]
    For the application of Proposition~\ref{prop: definitions of Lebesgue function and constant coincide} it is important
    that the supremum is taken over all \(f\in \cL^2(\mu)\). We explicitly do
    not write \(\opnorm{\eval_x \linProj_\mu}_\weight\), which corresponds to the
    supremum over \(f\in \funSpace\subseteq \cL^2(\mu)\) that may be smaller. The Lebesgue constant 
    bound finally follows from the Lebesgue function bound by taking the supremum over \(x\in \domain\).

    \item \textbf{Quality limit of the bound.}    
    This lower bound on the leverage is already well known \citep[e.g.][]{narayanChristoffelFunctionWeighted2016}. Its short
    proof uses an orthonormal basis \(\mBasis_1, \dots, \mBasis_m\) of
    \(\modelSpace\) with respect to \(\mu\). We assume \(\nu(\domain)=
    \norm{\frac1\weight}_\mu^2<\infty\) without loss of generality otherwise the
    claim is trivial. Since the supremum is larger than the average with respect to \(\frac1{\nu(\domain)}\nu(dx)\) we have
    \[
        \sup_{x\in \domain} \weight^2(x) K^\mu_m(x,x)
        \ge \frac1{\nu(\domain)}\int_\domain K^\mu_m(x,x) d\mu(x)
        \overset{\eqref{eq: repr. kernel basis representation}}= \frac1{\nu(\domain)}\sum_{k=1}^{m} \underbrace{\int_\domain \abs{\mBasis_k(x)}^2 d\mu(x)}_{=\norm{\mBasis_k}_{\mu}^2 = 1}
        = \frac{m}{\nu(\domain)}.
    \]
    If \(\weight^2(x)K^\mu_m(x,x)\) is constant in \(x\), then the first inequality is an equality.
    Conversely, the first inequality is strict if \(\weight^2(x)K^\mu_m(x,x)\) is not \(\nu\)-almost surely constant in \(x\). 
\end{steps}

\subsection{Proof of Theorem \ref{thm: lebesgue constant concentration}: Lebesgue constant concentration}

\begin{steps}[series=concentration-proof]
    \item\label{step: (random to continuous) reduction to unweighted norm}
    \textbf{Reduction to \(\weight\equiv1\).}
    Define the weighted model space
    \(\modelSpaceW\coloneq\set{\weight\model:\model\in\modelSpace}\) and the measure
    \[
        \tilde\mu\coloneq\weight^{-2}\mu
        =\frac{\rho}{\weight^2}\nu
        = \tilde \rho \nu,
        \quad\text{with}\quad \tilde \rho(x)\coloneq \frac{\rho(x)}{\weight^2(x)}.
    \]
    Since \(\weight>0\), the constant \(\gamma\) from
    Theorem~\ref{thm: lebesgue constant concentration} satisfies
    \[
        \sqrt{\tilde\rho(x)}=\frac{\sqrt{\rho(x)}}{\weight(x)},
        \qquad
        \norm{\sqrt{\tilde\rho}}_\infty=\gamma,
        \qquad
        \norm{\tilde\rho}_\infty=\gamma^2.
    \]
    For an orthonormal basis \(\mBasis_1, \dots, \mBasis_m\) of \(\modelSpace\) with respect to \(\mu\), the functions
    \(\mBasisW_j\coloneq\weight\mBasis_j \in \modelSpaceW\) then form an
    orthonormal basis of \(\modelSpaceW\) with respect to \(\tilde\mu\).
     The kernel representation
    \eqref{eq: repr. kernel basis representation} therefore gives
    \[
        \reprK_\modelSpaceW^{\tilde\mu}(x,y)
        =\weight(x)\weight(y)\reprK_\modelSpace^\mu(x,y),
    \]
    Similarly, we define the corresponding transformed regression using
    \[
        \tilde\mu_n \coloneq \weight^{-2}\mu_n
        = \frac1n\sum_{i=1}^n \tilde\omega_i \delta_{x_i}
        \qquad \text{with}\qquad
        \tilde\omega_i \coloneq \tilde\rho(x_i) = \frac{\rho(x_i)}{\weight^2(x_i)}.
    \]
    Using \eqref{eq: repr. kernel basis representation} the same basis transformation argument as above
    results in
    \[
        \reprK_\modelSpaceW^{\tilde\mu_n}(x,y)
        =\weight(x)\weight(y)\reprK_\modelSpace^{\mu_n}(x,y).
    \]
    Substituting these identities into Definition~\ref{def: lebesgue function
    and constant of L2 projection} yields
    \[
        \lebfun{1}{\linProj_{\tilde\mu}}{x}
        = \int \abs{\reprK_\modelSpaceW^{\tilde\mu}(x,y)} \tilde\mu(dy)
        = \int \weight(x)\weight(y)\abs{\reprK_\modelSpace^\mu(x,y)} \frac{d\mu(y)}{\weight^2(y)}
        = \lebfun{\weight}{\linProj_\mu}{x},
    \]
    and similarly \(\lebfun{\weight}{\linProj_{\mu_n}}{x}=\lebfun{1}{\linProj_{\tilde\mu_n}}{x}\).
    Here \(\linProj_{\tilde\mu}\) and \(\linProj_{\tilde\mu_n}\) project onto
    \(\modelSpaceW\). Taking suprema gives the same identities for the
    Lebesgue constants. This reduces the problem to the unweighted
    sup-norm on \(\modelSpaceW\) with the same sample measure \(\nu\) and \(\rho\) replaced by \(\tilde \rho\)
    leading to \(\tilde \mu\) and \(\tilde \mu_n\) in place of \(\mu\) and \(\mu_n\).

    \item \textbf{Empirical kernel representation using the Gram matrix and population basis.}
    We want to express both \(\reprK_\modelSpace^{\tilde\mu_n}\) and
    \(\reprK_\modelSpace^{\tilde\mu}\) in terms of the same basis, so that we can
    compare them. For this purpose let
    \(\mBasisVecW=(\mBasisW_1,\dots,\mBasisW_m)\) be the row vector of an
    \(L^2(\tilde\mu)\)-orthonormal basis of \(\modelSpaceW\).
    Then
    \[
        \reprK_\modelSpaceW^{\tilde\mu}(x,y)
        = \mBasisVecW(x)\mBasisVecW^\conT(y)
    \]
    and we will show
    \[
        \reprK_\modelSpaceW^{\tilde\mu_n}(x,y)
        = \mBasisVecW(x)\Gram_{\tilde\mu}^{-1}\mBasisVecW^\conT(y),
    \]
    for the \emph{Gram matrix} \(\Gram_{\tilde\mu}\) defined by \((\Gram_{\tilde\mu})_{ij}=\scp{\mBasisW_j}{\mBasisW_i}_{\tilde\mu_n}\) or equivalently
    \begin{equation}
        \label{eq: randomized gram matrix}
        \Gram_{\tilde\mu}\coloneq\int\mBasisVecW^\conT(y)\mBasisVecW(y)\tilde\mu_n(dy)
        =\frac1n\sum_{i=1}^n\tilde\rho(x_i)\mBasisVecW^\conT(x_i)\mBasisVecW(x_i).
    \end{equation}
    The sampling relation implies \(\E{\Gram_{\tilde\mu}}=\identity\). Moreover,
    the Gram matrix \(\Gram_{\tilde\mu}\) is invertible exactly when the least-squares
    minimizer is unique \citep[e.g.][Thm.~1.3]{benningUserfriendlyApproximationTheory2026}. Concentration around \(\identity\) will therefore
    ensure that the empirical projection is well defined.

    In the following we will always work on the event that \(\Gram_{\tilde \mu}\) is
    invertible. On this event the entries of \(\mBasisVecW\Gram_{\tilde\mu}^{-1/2}\) form an
    \(L^2(\tilde\mu_n)\)-orthonormal basis,
    since \(\int\mBasisVecW^\conT(y)\mBasisVecW(y)\tilde\mu_n(dy)=\Gram_{\tilde\mu}\).
    The kernel representation \eqref{eq: repr. kernel basis representation} therefore gives
    \begin{equation}
        \label{eq: empirical reproducing kernel representation}
        \reprK_\modelSpaceW^{\tilde\mu_n}(x,y)
        =\mBasisVecW(x)\Gram_{\tilde\mu}^{-1/2}
        (\Gram_{\tilde\mu}^{-1/2})^\conT\mBasisVecW^\conT(y)
        =\mBasisVecW(x)\Gram_{\tilde\mu}^{-1}\mBasisVecW^\conT(y),
    \end{equation}
    which was the claim. For the approximation of the Lebesgue function
    of \(L^2(\mu)\)-projection
    \[
        \lebfun{\weight}{\linProj_\mu}{x}
        = \lebfun{1}{\linProj_{\tilde\mu}}{x}
        = \int \abs{\reprK_\modelSpaceW^{\tilde\mu}(x,y)} \tilde\mu(dy)
        = \int \tilde\rho(y)\abs{\mBasisVecW(x)\mBasisVecW^\conT(y)} d\nu(y),
    \]
    with the Lebesgue function of randomized regression
    \[
        \lebfun{\weight}{\linProj_{\mu_n}}{x}
        = \lebfun{1}{\linProj_{\tilde\mu_n}}{x}
        = \int \abs{\reprK_\modelSpaceW^{\tilde\mu_n}(x,y)} \tilde\mu_n(dy)
        = \frac1n\sum_{i=1}^n \underbrace{\tilde\rho(x_i)}_{=\tilde \omega_i}\abs{\mBasisVecW(x)\Gram_{\tilde\mu}^{-1}\mBasisVecW^\conT(x_i)},
    \]
    there are therefore two sources of error: the distortion due to the Gram matrix
    being different from the identity and the monte-carlo integration error.
    Specifically, inserting the undistorted monte carlo approximation using the triangle inequality, we have
    \begin{align}
        \label{eq: Gram inverse distortion}
        &\abs{\lebfun{\weight}{\linProj}{x}
        - \lebfun{\weight}{\linProj_\mu}{x}}
        \\[-2ex]
        \nonumber
        &\le \underbrace{\frac1n \sum_{i=1}^n \tilde\omega_i
        \abs[\Big]{\mBasisVecW(x) \Gram_{\tilde\mu}^{-1} \mBasisVecW^\conT(x_i) - \overbrace{\mBasisVecW(x) \mBasisVecW^\conT(x_i)}^{=\reprK_\modelSpaceW^{\tilde\mu}(x, x_i)}}}_{
            \eqcolon \Delta^{\Gram}(x)
        }
        + \underbrace{\abs[\Bigg]{
            \frac1n \sum_{i=1}^n \tilde\omega_i\abs[\big]{\reprK_\modelSpaceW^{\tilde\mu}(x, x_i)} - \int \abs{\reprK_\modelSpaceW^{\tilde\mu}(x,y)}\tilde\mu(dy)}
        }_{
            \eqcolon \Delta^{\text{MC}}(x)
        }.
    \end{align}
    In the following we will bound both terms separately. The first term is
    controlled by the Gram matrix concentration and the second term by a
    concentration inequality for the Monte Carlo integration error.
    As we will see in the following, the Gram matrix concentration that ensures
    that \(\Delta^\Gram\) is sufficiently small also ensures that \(\Gram_{\tilde\mu}\) is invertible,
    so that we may work on this event without loss of generality.
    
    \item \textbf{Gram matrix concentration.}

    To control the distortion due to the Gram matrix, we use a concentration inequality for the Gram matrix,
    which was first shown by \citet{cohenStabilityAccuracyLeast2013} for
    the unweighted OLS case and later generalized to the WLS case \citet{cohenOptimalWeightedLeastsquares2017}.
    Both papers contained a small mistake in the definition of the function \(c(\epsilon)\), which was only corrected in the first paper \citep{cohenCorrectionStabilityAccuracy2019}.

    \begin{lemma}[Gram concentration {\citep[Thm.~1]{cohenStabilityAccuracyLeast2013}}]
        \label{lem: gram concentration} 
        Assume we are in the randomized regression setting of Definition \ref{def: randomized regression}.
        Let \(\Gram_\mu\) be the Gram matrix \eqref{eq: randomized gram matrix} of an
        \(L^2(\mu)\)-orthonormal basis of \(\modelSpace\), where \(m=\dim\modelSpace\). Then
        for \(\epsilon \in [0,1)\)
        \[
            \prob{\opnorm{\Gram_\mu - \identity}_2 > \epsilon}
            \le 2m \exp\bigl( - \tfrac{c(\epsilon) }{\norm{\lever_\modelSpace^\mu}_{\sqrt{\rho}}^2}n\bigr)
\]
        with \(c(\epsilon) \coloneq (1+\epsilon)\ln(1+\epsilon) - \epsilon \ge C \epsilon^2\) with \(C=2\ln 2 - 1 \approx 0.386\).
    \end{lemma}
    The lower bound \(c(\epsilon) \ge C\epsilon^2\), not contained in \citet{cohenStabilityAccuracyLeast2013}, follows from Lemma \ref{lem: slowly
    decreasing functions}.

    With this concentration bound on the Gram matrix one also obtains concentration
    inequalities for the inverse Gram matrix.

    \begin{lemma}[Bounds on the inverse Gram matrix]
        \label{lem: bounds on inverse gram matrix}
        Let \(\Gram_*\) be a Hermitian matrix. If \(\opnorm{\Gram_* - \identity}_2 \le \epsilon\) for some \(\epsilon \in [0, 1)\), then \(\Gram_*\) is invertible and
        \[
            \opnorm{\Gram_*^{-1}}_2 \le \tfrac1{1-\epsilon}
            \qquad \text{and} \qquad
            \opnorm{\Gram_*^{-1} - \identity}_2 \le \tfrac{\epsilon}{1-\epsilon}.
        \]
    \end{lemma}
    \begin{proof}
        By assumption all eigenvalues of \(\Gram_*\) are in
        \([1-\epsilon,1+\epsilon]\). Since \(\epsilon<1\), the matrix is
        positive definite and
        \(\opnorm{\Gram_*^{-1}}_2\le\frac1{1-\epsilon}\).
        And from \(\Gram_*^{-1} - \identity = \Gram_*^{-1}(\identity - \Gram_*)\)
        the second claim follows by sub-multiplicativity of the operator norm, that is
        \[
            \opnorm{\Gram_*^{-1} - \identity}_2
            \le \opnorm{\Gram_*^{-1}}_2 \opnorm{\identity - \Gram_*}_2
            \le \tfrac{\epsilon}{1-\epsilon}.
            \qedhere
        \]
    \end{proof}

    Before continuing the proof, we state a technical Lemma about the
    function \(c\) from Lemma \ref{lem: gram concentration} that will be used to
    optimize the constants.

    \begin{lemma}
        \label{lem: slowly decreasing functions}
        The function \(h(t) = \frac{c(t)}{t^2}\) is decreasing in \(t\ge 0\) for
        \(c(t) = (1+t)\ln(1+t) - t\). In particular,
        \begin{align*}
            h(t) &\in [h(1), h(0)] = \bigl[2\ln 2-1, \tfrac12\bigr] \subseteq [0.38, 0.5]
            && t \in [0,1]
        \end{align*}
        where the functions \(h\) is continuously extended to \(t=0\).
    \end{lemma}
    \begin{proof}
        Since \(c'(t) = \ln(1+t)\) and \(c''(t)=\frac1{1+t}\) we have
        \[
            c(t) \overset{\text{Taylor}}
            = \underbrace{c(0)}_{=0} + \underbrace{c'(0)}_{=0}t + t^2\int_0^1 c''(ts)(1-s) ds
            = t^2 \int_0^1 \frac{1-s}{1+ts} ds= t^2 h(t).
        \]
        With justification of the interchange of differentiation and integration \citep[e.g.][Thm.~6.28]{klenkeProbabilityTheoryComprehensive2014}
        we thereby have
        \[
            h'(t) = \int_0^1 \frac{d}{dt}\frac{1-s}{1+ts} ds = \int_0^1 \frac{-s(1-s)}{(1+ts)^2} ds < 0.
        \]
        The function \(h\) is therefore decreasing and we only need to compute \(h(1) = c(1) = 2\ln 2 -1\) and
        \(h(0) = \int_0^1 (1-s) ds = \frac12\).
    \end{proof}

    \item\label{step: (random to continuous) bound on gram distortion} \textbf{Bound on Gram distortion \(\Delta^\Gram\).}
    In the error expansion \eqref{eq: Gram inverse distortion} recall that the Gram error is given by
    \[
        \Delta^\Gram(x)
        = \frac1n \sum_{i=1}^n \tilde\omega_i
        \abs{\mBasisVecW(x) (\Gram_{\tilde\mu}^{-1} -\identity)\mBasisVecW^\conT(x_i)}.
    \]
    This is essentially an \(L^1\)-norm of the discrete measure
    \(\frac1n\sum_{i=1}^n\tilde\omega_i\delta_{x_i}\), whose total mass is at most
    \(\max_i \tilde \omega_i \le \norm{\tilde\rho}_\infty= \gamma^2\) using \(\tilde \omega_i = \tilde\rho(x_i)\). Cauchy-Schwarz therefore gives
    \begin{align*}
        \Delta^\Gram(x)
        \overset{\text{C.S.}}&\le \gamma
        \Bigl(\frac1n \sum_{i=1}^n \tilde\omega_i
        \abs[\big]{\mBasisVecW(x) (\Gram_{\tilde\mu}^{-1} -\identity)\mBasisVecW^\conT(x_i)}^2\Bigr)^{1/2}
        \\
        &= \gamma
        \Bigl(\mBasisVecW(x)(\Gram_{\tilde\mu}^{-1} -\identity)
        \underbrace{\frac1n \sum_{i=1}^n \tilde\omega_i\mBasisVecW^\conT(x_i) \mBasisVecW(x_i)}_{=\Gram_{\tilde\mu}}
        (\Gram_{\tilde\mu}^{-1} -\identity)\mBasisVecW^\conT(x)\Bigr)^{1/2}
        \\
        \overset{\text{C.S.}}&\le 
        \gamma
        \Bigl(\abs[\big]{\mBasisVecW(x)(\identity - \Gram_{\tilde\mu})(\Gram_{\tilde\mu}^{-1}-\identity)}_2 \abs[\big]{\mBasisVecW(x)}_2\Bigr)^{1/2}
        \\
        &\le \gamma\opnorm{\identity - \Gram_{\tilde\mu}}_2^{1/2} \opnorm{\Gram_{\tilde\mu}^{-1}-\identity}_2^{1/2} \abs{\mBasisVecW(x)}_2
    \end{align*}
    On the event \(\opnorm{\Gram_{\tilde\mu} - \identity}_2 \le \delta\) we also have  \(\opnorm{\Gram_{\tilde\mu}^{-1} - \identity}_2 \le\frac{\delta}{1-\delta}\)
    by Lemma \ref{lem: bounds on inverse gram matrix}. Combined with
    \(\abs{\mBasisVecW(x)}_2 = \lever_\modelSpaceW^{\tilde\mu}(x) = \weight(x)
    \lever_\modelSpace^\mu(x)\) this implies
    \[
        \Delta^\Gram(x)
        \le \tfrac{\delta}{\sqrt{1-\delta}} \gamma \lever_\modelSpaceW^{\tilde\mu}(x)
        \qquad\text{and}\qquad
        \sup_{x\in \domain} \Delta^\Gram(x)
        \le \tfrac{\delta}{\sqrt{1-\delta}} \gamma \norm{\lever_\modelSpace^\mu}_\weight.
    \]
    Solving for \(\delta\) in \(\eta = \frac{\delta}{\sqrt{1-\delta}}\), the only positive solution is
    \begin{equation}
        \label{eq: def delta_eta} 
        \delta_\eta =\tfrac{\eta}2\bigl(\sqrt{\eta^2 + 4} - \eta\bigr)
        = \tfrac{2\eta}{\sqrt{\eta^2 + 4} + \eta}.
    \end{equation}
    Since \(\Gram_{\tilde\mu}=\Gram_\mu\), we can apply Lemma \ref{lem: gram concentration}
    directly to the original regression matrix. For every finite
    \(\eta\ge0\), we have \(\delta_\eta<1\), so the event
    \(\opnorm{\Gram_\mu-\identity}_2\le\delta_\eta\) ensures both
    invertibility and the stated distortion bounds. Thus, including
    the event that \(\Gram_{\tilde\mu}\) is invertible by convention, we obtain
    \[
    \left.\begin{aligned}[c]
        \prob[\Big]{\Delta^\Gram(x) > \eta \gamma\lever_\modelSpaceW^{\tilde\mu}(x)}
        \\
        \prob[\Big]{\sup_{x\in \domain}\Delta^\Gram(x) > \eta \gamma\norm{\lever_\modelSpace^\mu}_\weight}
    \end{aligned}
    \right\} \le \prob{\opnorm{\Gram_\mu - \identity}_2 > \delta_\eta}
    \overset{\text{Lem.~\ref{lem: gram concentration}}}\le 
    2m \exp\Bigl(-g(\eta)\frac{n}{\norm{\lever_\modelSpace^\mu}_{\sqrt{\rho}}^2}\Bigr)
    \]
    with \(g(t) \coloneq c(\delta_t)\) where \(c(t) = (1+t)\ln(1+t) - t\) is the function from Lemma \ref{lem: gram concentration}.
    Observe that we have bounded both the pointwise and uniform Gram distortion error.
    For the Monte Carlo error we will need two different arguments.

    \begin{lemma}[Properties of the function \(g\)]
        \label{lem: property of g}
        The function \(g(t)\) is increasing in \(t\ge 0\) from \(g(0)= 0\)
        and sub-homogeneous on \([0,1]\), that is \(g(\alpha \epsilon) \ge g(\alpha)\epsilon^2\) for all \(\epsilon, \alpha \in [0,1]\).
    \end{lemma}
    \begin{remark}
        For \(\epsilon = 1\) we have \(g(\alpha \epsilon) =
        g(\alpha)\epsilon^2\) and \(g(\alpha)\) is therefore the largest
        possible constant \(a\) such that \(a\epsilon^2\) forms
        a lower bound for all \(\epsilon \in [0,1]\). This will later be key to
        simplify \(g(\eta)\).
    \end{remark}
    \begin{proof}
        \(g(0)=0\) is an immediate consequence of the definition as \(\delta_0 = 0\). 

        Next, we will show that the function \(g\) is increasing. Observe that \(\delta_t\) is increasing, since the derivative of \(\delta_t\) is
        \[
            \tfrac{d}{dt}\delta_t
            = \tfrac{2}{\sqrt{t^2 + 4} + t}
            - \tfrac{2t}{\sqrt{t^2+4}(\sqrt{t^2+4}+t)}
            = \tfrac{8}{\sqrt{t^2+4}(\sqrt{t^2+4}+t)^2}>0.
        \]
        Since \(c'(t) = \ln(1+t) > 0\), \(c\) is increasing and therefore \(g(t) = c(\delta_t)\) is increasing as well.

        Finally, we prove the sub-homogeneity property.
        By Lemma \ref{lem: slowly decreasing functions} we have that \(h(t) =
        \frac{c(t)}{t^2}\) is
        decreasing. This implies that \(h(\delta_t)\) is decreasing, as \(\delta_t\) is increasing
        and therefore \(g(t)/t^2\) is decreasing since
        \[
            \tfrac{g(t)}{t^2}
            \overset{\text{def.~}g}= \tfrac{c(\delta_t)}{t^2}
            \overset{\text{def.~}h}= h(\delta_t) \tfrac{\delta_t^2}{t^2}
            \overset{\text{\eqref{eq: def delta_eta}}}= h(\delta_t) \bigl(\tfrac{2}{\sqrt{t^2 + 4} + t}\bigr)^2.
        \]
        As \(\alpha \epsilon \le \alpha\) we have \(\frac{g(\alpha \epsilon)}{(\alpha \epsilon)^2} \ge \frac{g(\alpha)}{\alpha^2}\) and thus
        \(g(\alpha \epsilon) \ge g(\alpha)\epsilon^2\).
    \end{proof}

    \item\label{step: (random to continuous) pointwise bound on MC}
    \textbf{Hoeffding bound on pointwise Monte Carlo error \(\Delta^{\text{MC}}\).}
    For the pointwise Monte Carlo error
    \[
        \Delta^{\text{MC}}(x)
        = \abs[\Bigg]{\frac1n \sum_{i=1}^n \tilde\omega_i\abs[\big]{\reprK_\modelSpaceW^{\tilde\mu}(x, x_i)} - \int \abs{\reprK_\modelSpaceW^{\tilde\mu}(x,y)}\tilde\mu(dy)}
    \]
    we want to apply Hoeffding's inequality
    to the real valued random variables \(\tilde\omega_i\abs{\reprK_\modelSpaceW^{\tilde\mu}(x, x_i)}\)
    and must therefore show that these summands are bounded. Cauchy-Schwarz implies
    \[
        \abs{\reprK_\modelSpaceW^{\tilde\mu}(x, x_i)}
        = \abs{\mBasisVecW(x)\mBasisVecW^\conT(x_i)}
        \le \abs{\mBasisVecW(x)}_2 \abs{\mBasisVecW(x_i)}_2
        = \lever_\modelSpaceW^{\tilde\mu}(x) \lever_\modelSpaceW^{\tilde\mu}(x_i)
        = \lever_\modelSpaceW^{\tilde\mu}(x) \weight(x_i) \lever_\modelSpace^\mu(x_i)
    \]
    Using \(\tilde\omega_i = \tilde\rho(x_i) = \frac{\rho(x_i)}{\weight^2(x_i)}\) we then have
    \[
        \tilde\omega_i\abs{\reprK_\modelSpaceW^{\tilde\mu}(x, x_i)}
        \le \sqrt{\tilde\rho(x_i)}\lever_\modelSpaceW^{\tilde\mu}(x)\tfrac{\sqrt{\rho(x_i)}}{\cancel{\weight(x_i)}}\cancel{\weight(x_i)}\lever_\modelSpace^\mu(x_i)
        \le \gamma\lever_\modelSpaceW^{\tilde\mu}(x)\norm{\lever_\modelSpace^\mu}_{\sqrt{\rho}}
        \eqcolon R,
    \]
    The summands in \(\Delta^{\text{MC}}\) are therefore contained in the
    interval \([0, R]\).  As they are equal in expectation to the second term
    \(\E{\tilde\omega_i\abs{\reprK_\modelSpaceW^{\tilde\mu}(x, x_i)}} = \int
    \abs{\reprK_\modelSpaceW^{\tilde\mu}(x,y)}\tilde\mu(dy)\) we may therefore apply
    Hoeffding's inequality \citep[Thm.~2]{hoeffdingProbabilityInequalitiesSums1963} to get
    \begin{align*}
        &\prob[\big]{\Delta^{\text{MC}}(x) > \delta \gamma\lever_\modelSpaceW^{\tilde\mu}(x)}
        \\
        &= \prob[\Big]{
            \abs[\Big]{\frac1n \sum_{i=1}^n \tilde\omega_i\abs{\reprK_\modelSpaceW^{\tilde\mu}(x, x_i)} - \E{\tilde\omega_i\abs{\reprK_\modelSpaceW^{\tilde\mu}(x, x_i)}}}
            > \delta\gamma\lever_\modelSpaceW^{\tilde\mu}(x)
        }
        \\
        &\le 2\exp\Bigl(-\frac{2n\delta^2\gamma^2\lever_\modelSpaceW^{\tilde\mu}(x)^2}{R^2}\Bigr)
        = 2\exp\Bigl(-2\delta^2\frac{n}{\norm{\lever_\modelSpace^\mu}_{\sqrt{\rho}}^2}\Bigr).
    \end{align*}
    Using \(\alpha \in (0,1)\) we consequently have for all \(\epsilon \in [0,1]\)
    by the stochastic triangle inequality
    \begin{align*}
        \nonumber
        &\prob[\big]{\abs{\lebfun{\weight}{\linProj}{x} - \lebfun{\weight}{\linProj_\mu}{x}} > \epsilon\gamma\lever_\modelSpaceW^{\tilde\mu}(x)}
        \\
        \nonumber
        &\le \prob{\Delta^\Gram(x) > \alpha\epsilon \gamma\lever_\modelSpaceW^{\tilde\mu}(x)}
        + \prob{\Delta^{\text{MC}}(x) > (1-\alpha)\epsilon \gamma\lever_\modelSpaceW^{\tilde\mu}(x)}
        \\
        &\le 2m \exp\Bigl(-g(\alpha\epsilon)\frac{n}{\norm{\lever_\modelSpace^\mu}_{\sqrt{\rho}}^2}\Bigr)
        + 2\exp\Bigl(-2(1-\alpha)^2\epsilon^2\frac{n}{\norm{\lever_\modelSpace^\mu}_{\sqrt{\rho}}^2}\Bigr)
    \intertext{
        with \(g(t) \coloneq c(\delta_t)\) as defined in \ref{step: (random to continuous) bound on gram distortion}. 
        Using \(g(\alpha \epsilon) \ge g(\alpha)\epsilon^2\) from Lemma \ref{lem: property of g}
        and joining the two terms we get
    }
        &\le 2(m+1) \exp\Bigl(-\underbrace{\min\set[\big]{g(\alpha), 2(1-\alpha)^2}}_{\coloneq \kappa(\alpha)}\frac{n\epsilon^2}{\norm{\lever_\modelSpace^\mu}_{\sqrt{\rho}}^2}\Bigr).
    \end{align*}
    We now want to maximize the rate \(\kappa(\alpha)\) over \(\alpha\).
    As \(g\) is increasing (Lemma \ref{lem: property of g}) and the second term decreasing in \(\alpha\),
    a unique solution exists and can be found by balancing the terms in
    \(\kappa(\alpha)\). Numerical optimization suggests a maximum of more than \(0.1177\in [\frac19, \frac18)\)
    at a point close to \(\alpha \coloneq 3/4\) (Figure \ref{fig: bound optimization}).
The choice \(\alpha=3/4\) already gives \(\kappa(3/4)>1/9\).
    Consequently, for all \(\epsilon \in [0,1]\)
    \begin{equation}
        \label{eq: pointwise lebesgue function concentration}
        \prob[\Big]{\abs{\lebfun{\weight}{\linProj}{x} - \lebfun{\weight}{\linProj_\mu}{x}} > \epsilon\gamma\weight(x)\lever_\modelSpace^\mu(x)}
        \le 2(m+1) \exp\Bigl(-\frac{n\epsilon^2}{9\norm{\lever_\modelSpace^\mu}_{\sqrt{\rho}}^2}\Bigr).
    \end{equation}
    Using \(\lever_\modelSpaceW^{\tilde\mu}(x)=\weight(x)\lever_\modelSpace^\mu(x)\) and reordering
    proves the claimed high probability bound, including uniqueness of the
    least-squares minimizer by the invertibility of the Gram matrix
    \citep[Thm.~1.3]{benningUserfriendlyApproximationTheory2026}, which was
    tacitly included. The condition on \(n\) stems from
    the assumption \(\epsilon\in [0,1]\).

    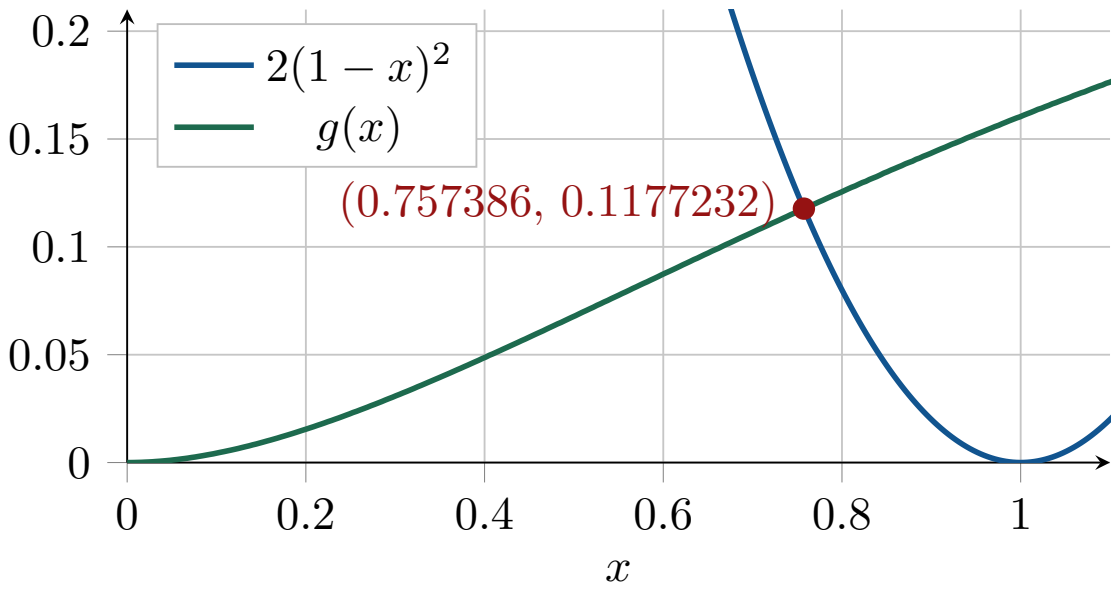
\begin{figure}
        \centering
        \resizebox{0.5\linewidth}{!}{\begin{tikzpicture}
\begin{axis}[
    width=9cm,
    height=5cm,
    xmin=0, xmax=1.1,
    ymin=0, ymax=0.21,
    axis lines=left,
    xlabel={$x$},
    ylabel={},
    grid=both,
    major grid style={gray!45},
    minor grid style={gray!20},
    tick align=outside,
    xtick={0,0.2,0.4,0.6,0.8,1},
    ytick={0,0.05,0.10,0.15,0.20},
    yticklabel style={
        /pgf/number format/fixed,
        /pgf/number format/precision=2
    },
    samples=300,
    domain=0:1.2,
    enlargelimits=false,
    clip=true,
    legend style={
        at={(0.03,0.97)},
        anchor=north west,
        fill=white,
        draw=gray!50
    },
    declare function={
        delta(\x) = 2*\x/(sqrt(\x^2 + 4) + \x);
        cfun(\x) = (1+\x)*ln(1+\x) - \x;
        g(\x) = cfun(delta(\x));
    },
    every node/.style={font=\small},
    scale=1,
]

\addplot[very thick, blue]{2*(1-x)^2};
\addlegendentry{$2(1-x)^2$}

\addplot[very thick, green!90!white]{g(x)};
\addlegendentry{$g(x)$}

\addplot[only marks, mark=*, mark size=2.2pt, red!75!black]
coordinates {(0.757386,0.1177232)};

\node[anchor=east, xshift=-2pt, yshift=1pt, text=red!75!black]
at (axis cs:0.757386,0.1177232) {$\,(0.757386,\,0.1177232)$};

\end{axis}
\end{tikzpicture}
 }
        \caption{Maximization of \(\kappa(\alpha) = \min\set{g(\alpha), 2(1-\alpha)^2}\).}
        \label{fig: bound optimization}
    \end{figure}

    \item
    \textbf{Uniform bound on the Monte Carlo error \(\Delta^{\text{MC}}\).}
    The uniform bound requires arguments from the  `uniform law of large numbers' theory \citep[e.g.][Ch.~4]{wainwrightHighDimensionalStatisticsNonAsymptotic2019}.
    The vector \(\mBasisVecW(x)\) satisfies
    \[
        \abs{\mBasisVecW(x)}_2 \overset{\eqref{eq: repr. kernel basis representation}+\text{Lem.~\ref{lem: leverage kernel representation}}}= \lever_\modelSpaceW^{\tilde\mu}(x) = \weight(x)\lever_\modelSpace^\mu(x) \le \norm{\lever_\modelSpace^\mu}_\weight,
    \]
    Define \(\mBasisVecW_\rho(y)\coloneq\tilde\rho(y)\mBasisVecW(y)\). In the term \(\tilde\omega_i\reprK_\modelSpaceW^{\tilde\mu}(x,x_i) = \mBasisVecW(x)\mBasisVecW_\rho^\conT(x_i) = \scp{\mBasisVecW(x)}{\mBasisVecW_\rho(x_i)}\)
    we now replace \(\mBasisVecW(x)\) by an arbitrary vector \(v\) with
    \(\abs{v}_2 \le \norm{\lever_\modelSpace^\mu}_\weight\). Specifically, for the choice \(Y\sim\nu\)
    we have
    \begin{align*}
        \sup_{x\in \domain} \Delta^{\text{MC}}(x)
        &= \sup_{x\in \domain}
        \abs[\bigg]{\frac1n \sum_{i=1}^n \tilde\omega_i\abs[\big]{\reprK_\modelSpaceW^{\tilde\mu}(x, x_i)} - \int \abs{\reprK_\modelSpaceW^{\tilde\mu}(x,y)}\tilde\mu(dy)}
        \\
        &\le
        \sup_{\abs{v}_2 \le \norm{\lever_\modelSpace^\mu}_\weight}
        \abs[\bigg]{\frac1n \sum_{i=1}^n \abs[\big]{\scp{v}{\mBasisVecW_\rho(x_i)}} - \E{\abs{\scp{v}{\mBasisVecW_\rho(Y)}}}}
        \eqcolon F(\mBasisVecW_\rho(x_1), \dots, \mBasisVecW_\rho(x_n)).
    \end{align*}
    Using the terms
    \begin{align*}
        F_+ &\coloneq \sup_{\abs{v}_2 \le \norm{\lever_\modelSpace^\mu}_\weight}Z_v
        &
        Z_v &\coloneq \frac1n \sum_{i=1}^n \abs[\big]{\scp{v}{\mBasisVecW_\rho(x_i)}} - \E{\abs{\scp{v}{\mBasisVecW_\rho(Y)}}}
        \\
        F_- &\coloneq \sup_{\abs{v}_2 \le \norm{\lever_\modelSpace^\mu}_\weight}(-Z_v)
    \end{align*}
    we observe using \(\max\set{a,-a} = \abs{a}\) that
    \[
        F\coloneq F(\mBasisVecW_\rho(x_1), \dots, \mBasisVecW_\rho(x_n))
        \overset{\text{def.}}= \sup_{\abs{v}_2 \le \norm{\lever_\modelSpace^\mu}_\weight}\abs{Z_v}
        = \max\set{F_+, F_-}.
    \]
    We will first bound the expectation of \(F_+\) and \(F_-\) and then apply McDiarmid's inequality to
    get a high probability bound.
    \begin{steps}
    \item\textbf{Bound on the expectation of \(F_\pm\).} The first step to tackle the
    expectation of \(F_\pm\) is to apply a symmetrization argument. This approach is standard,
    but we could not find a fitting result in the literature, e.g.\
    \citep[Lem.~11.4]{boucheronConcentrationInequalitiesNonasymptotic2013} assumes centered random variables
    and \citep[Prop.~4.11]{wainwrightHighDimensionalStatisticsNonAsymptotic2019} would result
    in an absolute value around the average value inside the sup. So we
    do this manually. Recall that \(x_1,\dots, x_n\) are iid sampled from
    \(\nu\). Let \(y_1,\dots, y_n\)
    be an independent copy of \(x_1,\dots, x_n\) and \(\epsilon_1,\dots,
    \epsilon_n \sim\unif{\set{\pm 1}}\) be independent Rademacher random variables. Since \(\sup\)
    is a convex function, we have by Jensen's inequality applied to
    \(\eSym_{y}\) that
    \begin{align*}
        \E{F_\pm}
        &= \E[\bigg]{\sup_{\abs{v}_2 \le \norm{\lever_\modelSpace^\mu}_\weight} \pm\frac1n \sum_{i=1}^n \Bigl(\abs[\big]{\scp{v}{\mBasisVecW_\rho(x_i)}} - \eSym_y[\abs[\big]{\scp{v}{\mBasisVecW_\rho(y_i)}}]\Bigr)}
        \\
        \overset{\text{Jensen}}&\le
        \E[\bigg]{\sup_{\abs{v}_2 \le \norm{\lever_\modelSpace^\mu}_\weight} \pm\frac1n \sum_{i=1}^n \Bigl(\abs[\big]{\scp{v}{\mBasisVecW_\rho(x_i)}} - \abs[\big]{\scp{v}{\mBasisVecW_\rho(y_i)}}\Bigr)}
        \\
        \overset{\text{symmetry}}&=
        \E[\bigg]{\sup_{\abs{v}_2 \le \norm{\lever_\modelSpace^\mu}_\weight} \frac1n \sum_{i=1}^n \epsilon_i\bigl(\abs[\big]{\scp{v}{\mBasisVecW_\rho(x_i)}} - \abs[\big]{\scp{v}{\mBasisVecW_\rho(y_i)}}\bigr)}
        \\
        &\le
        \E[\bigg]{\sup_{\abs{v}_2 \le \norm{\lever_\modelSpace^\mu}_\weight} \frac1n \sum_{i=1}^n \epsilon_i\abs[\big]{\scp{v}{\mBasisVecW_\rho(x_i)}}
        + \sup_{\abs{v}_2 \le \norm{\lever_\modelSpace^\mu}_\weight} \frac1n \sum_{i=1}^n -\epsilon_i\abs[\big]{\scp{v}{\mBasisVecW_\rho(y_i)}}}
        \\
        &\le 2\E[\bigg]{\sup_{\abs{v}_2 \le \norm{\lever_\modelSpace^\mu}_\weight} \frac1n \sum_{i=1}^n \epsilon_i\abs[\big]{\scp{v}{\mBasisVecW_\rho(x_i)}}}.
    \end{align*}
    Observe that we do not have an absolute value around the average value which citing
    \citep[Prop~4.11]{wainwrightHighDimensionalStatisticsNonAsymptotic2019} would have caused.
    This is important for the application of the contraction principle in the next step.
    So far we have only worked with the real random variables \(\abs{\scp{v}{\mBasisVecW_\rho(x_i)}}\).
    However, as we are removing the absolute value in the following, we need to
    distinguish between the real and complex case.
    \begin{casebycase}
        \item \(\field = \real\): 
        We may use the standard contraction principle \citep[Thm.~11.6]{boucheronConcentrationInequalitiesNonasymptotic2013}
        as the absolute value is a \(1\)-Lipschitz function that vanishes
        at \(0\), such that
        \begin{align*}
            \E{F_\pm}
            &\le 2\E[\Big]{
                \sup_{\abs{v}_2 \le \norm{\lever_\modelSpace^\mu}_\weight}
                \abs[\Big]{
                    \frac1n \sum_{i=1}^n \epsilon_i \scp{v}{\mBasisVecW_\rho(x_i)}
                }
            }
            \\
            &= 2\E[\Big]{
                \sup_{\abs{v}_2 \le \norm{\lever_\modelSpace^\mu}_\weight}
                \abs[\Big]{
                    \scp[\Big]{v}{\frac1n \sum_{i=1}^n \epsilon_i\mBasisVecW_\rho(x_i)}
                }
            }
            \\
            &= 2\norm{\lever_\modelSpace^\mu}_\weight
            \E[\Big]{
                \abs[\Big]{\frac1n \sum_{i=1}^n \epsilon_i\mBasisVecW_\rho(x_i)}_2
            }
            \\
            \overset{\text{Jensen}}&\le \frac{2\norm{\lever_\modelSpace^\mu}_\weight}n
            \E[\Big]{
                \abs[\Big]{\sum_{i=1}^n \epsilon_i\mBasisVecW_\rho(x_i)}_2^2
            }^{\frac12}.
        \end{align*}
        Since the Rademacher random variables are independent with mean zero and
        variance \(\E{\epsilon_i^2} = 1\), the mixed terms vanish and we get
        \[
            \E{F_{\pm}}
            \le \frac{2\norm{\lever_\modelSpace^\mu}_\weight}n
            \Bigl(
                \sum_{i=1}^n \E[\big]{\abs[\big]{\mBasisVecW_\rho(x_i)}_2^2}
            \Bigr)^{\frac12}.
        \]

        \item \(\field = \complex\): In this case we treat
        \(\scp{v}{\mBasisVecW_\rho(x_i)} = \Re(\scp{v}{\mBasisVecW_\rho(x_i)}) +
        i\Im(\scp{v}{\mBasisVecW_\rho(x_i)})\) as a two-dimensional real vector and
        the absolute value \((a+ib) \mapsto \sqrt{a^2 + b^2}\) is the
        \(1\)-Lipschitz function on \(\real^2\) that vanishes at \(0\).
        This requires a vector-valued version of the contraction principle,
        which is provided by \citet[Cor.~1,
        p.~6]{maurerVectorContractionInequalityRademacher2016}. With it we get
        with \(\epsilon_{i,1}, \epsilon_{i,2}\) independent Rademacher random variables and \(\zeta_i = \epsilon_{i,1} + i\epsilon_{i,2}\).
        \begin{align*}
            \E{F_\pm}
            &\le 2\E[\bigg]{\sup_{\abs{v}_2 \le \norm{\lever_\modelSpace^\mu}_\weight} \frac1n \sum_{i=1}^n \epsilon_i\abs[\big]{\scp{v}{\mBasisVecW_\rho(x_i)}}}.
            \\
            &\le 2\sqrt{2}\E[\Big]{
                \sup_{\abs{v}_2 \le \norm{\lever_\modelSpace^\mu}_\weight}
                \abs[\Big]{
                    \frac1n \sum_{i=1}^n
                    \underbrace{
                    \epsilon_{i,1} \Re(\scp{v}{\mBasisVecW_\rho(x_i)})
                    + \epsilon_{i,2} \Im(\scp{v}{\mBasisVecW_\rho(x_i)})
                    }_{=\Re\bigl(\overline{\zeta_i} \scp{v}{\mBasisVecW_\rho(x_i)}\bigr)}
                }
            }
            \\
            &= 2\sqrt{2}\E[\Big]{
                \sup_{\abs{v}_2 \le \norm{\lever_\modelSpace^\mu}_\weight}
                \abs[\Big]{
                    \Re\Bigl(\scp[\Big]{v}{\frac1n \sum_{i=1}^n\zeta_i \mBasisVecW_\rho(x_i)}\Bigr)
                }
            }
            \\
            &= 2\sqrt{2}\norm{\lever_\modelSpace^\mu}_\weight\E[\Big]{
                \abs[\Big]{\frac1n \sum_{i=1}^n\zeta_i \mBasisVecW_\rho(x_i)}_2
            }
            \\
            \overset{\text{Jensen}}&\le \frac{2\sqrt{2}\norm{\lever_\modelSpace^\mu}_\weight}n
            \E[\Big]{\abs[\Big]{\sum_{i=1}^n \zeta_i \mBasisVecW_\rho(x_i)}_2^2}^{\frac12}.
        \end{align*}
        Since the \(\zeta_i\) are independent random variables in \(\complex\) with mean zero,
        the mixed terms vanish and we get
        \[
            \E[\Big]{\abs[\Big]{\sum_{i=1}^n \zeta_i \mBasisVecW_\rho(x_i)}_2^2}
            = \sum_{i=1}^n \E{\abs{\zeta_i \mBasisVecW_\rho(x_i)}_2^2}
            = \sum_{i=1}^n \underbrace{\E{\abs{\zeta_i}_2^2}}_{=2} \E{\abs{\mBasisVecW_\rho(x_i)}_2^2},
        \]
        using the scaling property of the complex two norm \(\abs{\zeta_i\mBasisVecW_\rho(x_i)}_2 = \abs{\zeta_i}\abs{\mBasisVecW_\rho(x_i)}_2\)
        and independence.
    \end{casebycase}
    In conclusion, we have for both the real and complex case
    \[
        \E{F_{\pm}}
        \le \frac{c_\field\norm{\lever_\modelSpace^\mu}_\weight}n
        \Bigl(
            \sum_{i=1}^n \E[\big]{\abs[\big]{\mBasisVecW_\rho(x_i)}_2^2}
        \Bigr)^{\frac12}.
    \]
    with \(c_\real= 2\) and \(c_\complex = 4\).
    Since \(\mBasisW_1, \dots, \mBasisW_m\) are orthonormal with respect to \(L^2(\tilde\mu)\),
    each summand is bounded by
    \[
        \E{\abs{\mBasisVecW_\rho(x_i)}_2^2}
        =\sum_{k=1}^m\int\tilde\rho(x)^2\abs{\mBasisW_k(x)}^2\nu(dx)
        =\sum_{k=1}^m\int\tilde\rho(x)\abs{\mBasisW_k(x)}^2\tilde\mu(dx)
        \le\norm{\tilde\rho}_\infty m.
    \]
    Together with the previous bound and \(\norm{\tilde \rho}_\infty=\gamma^2\), this implies
    \[
        \E{F_{\pm}}
        \le c_\field \gamma\norm{\lever_\modelSpace^\mu}_\weight \sqrt{\tfrac{m}{n}}.
    \]

    \item \textbf{Concentration with McDiarmid's inequality.}
    We will now show concentration of both \(F_+\) and \(F_-\) around their expectations using McDiarmid's inequality.
    To apply McDiarmid's inequality, we need to show that \(F_\pm=F_\pm(\mBasisVecW_\rho(x_1), \dots, \mBasisVecW_\rho(x_n))\) has the bounded difference property. Recall that
    any of its inputs \(\mBasisVecW_\rho(x_i)\) have the property
    \[
        \abs{\mBasisVecW_\rho(x_i)}_2
        = \abs{\tilde\rho(x_i)\mBasisVecW(x_i)}_2
        \le \gamma\abs[\Big]{\tfrac{\sqrt{\rho(x_i)}}{\weight(x_i)} \mBasisVecW(x_i)}_2
        \le \gamma\norm{\lever_\modelSpace^\mu}_{\sqrt{\rho}}.
    \]
    We must therefore show that there exists a constant \(c > 0\) such that for all
    \(y_i\) in the set 
    \[
        U \coloneq \set{y \in \field^m : \abs{y}_2 \le \gamma\norm{\lever_\modelSpace^\mu}_{\sqrt{\rho}}}
    \]
    we have
    \[
        \sup_{y_i' \in U}
        \!\abs[\big]{
            F(y_1, \dots, y_{i-1}, y_i, y_{i+1}, \dots, y_n)
            - F(y_1, \dots, y_{i-1}, y_i', y_{i+1}, \dots, y_n)
        } \le c.
    \]
    Due to the symmetry in the definition of \(F_\pm\), we may only consider \(i=1\) without loss of
    generality. Let \(V=\set{v\in\field^m:\abs{v}_2\le\norm{\lever_\modelSpace^\mu}_\weight}\).
    Indeed, recall that for
    \[
        Z_v(y_1) = Z_v(y_1, \dots, y_n)
        \coloneq \frac1n \sum_{i=1}^n \abs[\big]{\scp{v}{y_i}} - \E{\abs{\scp{v}{\mBasisVecW_\rho(Y)}}}
    \]
    we have \(F_\pm(y_1) \coloneq F_\pm(y_1, \dots, y_n) = \sup_{v\in V} \pm Z_v(y_1, \dots, y_n)\). Then
    \[
        \sup_{y_1'\in U}
        \abs[\big]{F_+(y_1) - F_+(y_1')}
        = \sup_{y_1'\in U}
        \abs[\Big]{\sup_{v\in V} \inf_{v'\in V}Z_v(y_1) -  Z_{v'}(y_1')}
        \le \sup_{y_1'\in U} \sup_{v\in V}
        \abs[\big]{Z_v(y_1) - Z_v(y_1')}
    \]
    and similarly
    \[
        \sup_{y_1'\in U}
        \abs[\big]{F_-(y_1) - F_-(y_1')}
        = \sup_{y_1'\in U}
        \abs[\Big]{\sup_{v'\in V} \inf_{v\in V}Z_{v'}(y_1') -  Z_{v}(y_1)}
        \le \sup_{y_1'\in U} \sup_{v\in V}
        \abs[\big]{Z_v(y_1) - Z_v(y_1')}
    \]
    thus we have by the Cauchy-Schwarz inequality
    \begin{align*}
        \abs[\big]{Z_v(y_1) -Z_v(y_1')}
        = \tfrac1n\abs[\big]{\abs{\scp{v}{y_1}} - \abs{\scp{v}{y_1'}}}
        &\le \max_{y\in \set{y_1,y_1'}}\tfrac1n\abs{\scp{v}{y}}
        \\
        \overset{\smash{\text{C.S.}}}&\le \sup_{y\in U}\tfrac1n\abs{v}_2 \abs{y}_2
        \le \tfrac1n \gamma\norm{\lever_\modelSpace^\mu}_{\sqrt{\rho}}\norm{\lever_\modelSpace^\mu}_\weight,
    \end{align*}
    where we use \(v\in V\) and \(y_1,y_1'\in U\), so that
    \(\abs{v}_2\le\norm{\lever_\modelSpace^\mu}_\weight\), whereas
    \(\abs{y_1}_2,\abs{y_1'}_2\le\gamma\allowbreak\norm{\lever_\modelSpace^\mu}_{\sqrt{\rho}}\).
    Put together, this implies
    \[
        \sup_{y_1'\in U}
        \abs[\big]{F_\pm(y_1, \dots, y_n) - F_\pm(y_1', y_2, \dots, y_n)}
        \le \tfrac{1}n\gamma\norm{\lever_\modelSpace^\mu}_{\sqrt{\rho}}\norm{\lever_\modelSpace^\mu}_\weight.
    \]
    McDiarmid's bounded difference inequality \citep[e.g.][Thm.~6.2]{boucheronConcentrationInequalitiesNonasymptotic2013}
    then implies
    \begin{align*}
        &\prob[\big]{F_\pm(\mBasisVecW_\rho(x_1), \dots, \mBasisVecW_\rho(x_n)) - \E{F_\pm(\mBasisVecW_\rho(x_1), \dots, \mBasisVecW_\rho(x_n))} > t}
        \\
        &\le \exp\Bigl(-\frac{2nt^2}{\gamma^2\norm{\lever_\modelSpace^\mu}_{\sqrt{\rho}}^2\norm{\lever_\modelSpace^\mu}_\weight^2}\Bigr).
    \end{align*}

    \item\textbf{Assembly and optimization.}
    Put together we have for \(\alpha\in [0,1]\)
    \begin{align*}
        &\prob[\big]{\abs{\lebconst{\weight}{\linProj} - \lebconst{\weight}{\linProj_\mu}} > \epsilon \gamma\norm{\lever_\modelSpace^\mu}_\weight}
        \\
        &\le \prob[\Big]{\sup_{x\in \domain} \abs{\lebfun{\weight}{\linProj}{x} - \lebfun{\weight}{\linProj_\mu}{x}} > \epsilon \gamma\norm{\lever_\modelSpace^\mu}_\weight}
        \\
        &\le \prob[\Big]{\sup_{x\in \domain}\Delta^\Gram(x) > \alpha\epsilon \gamma\norm{\lever_\modelSpace^\mu}_\weight}
        + \prob[\Big]{\sup_{x\in \domain}\Delta^{\text{MC}}(x) > (1-\alpha)\epsilon \gamma\norm{\lever_\modelSpace^\mu}_\weight}
        \\
        &\le 2m \exp\Bigl(-g(\alpha\epsilon)\frac{n}{\norm{\lever_\modelSpace^\mu}_{\sqrt{\rho}}^2}\Bigr)
        + \prob[\Big]{F(\mBasisVecW_\rho(x_1), \dots, \mBasisVecW_\rho(x_n)) > (1-\alpha)\epsilon \gamma\norm{\lever_\modelSpace^\mu}_\weight}
    \end{align*}
    with \(g(t) = c(\delta_t)\), \(c(t) = (1+t)\ln(1+t) - t\) and \(\delta_t\) as defined in \eqref{eq: def delta_eta}.
    Using \(F=\max\set{F_+, F_-}\) we have
    \begin{align*}
        &\prob[\Big]{F > (1-\alpha)\epsilon \gamma\norm{\lever_\modelSpace^\mu}_\weight}
        \\
        &\le
        \prob[\Big]{F_+ > (1-\alpha)\epsilon \gamma\norm{\lever_\modelSpace^\mu}_\weight}
        + \prob[\Big]{F_- > (1-\alpha)\epsilon \gamma\norm{\lever_\modelSpace^\mu}_\weight}
    \end{align*}
    And with the bound on the expectations of \(F_\pm\) and McDiarmid's inequality we have
    \begin{align*}
        &\prob[\Big]{F > (1-\alpha)\epsilon \gamma\norm{\lever_\modelSpace^\mu}_\weight}
        \\
        &\le 2\max_{\sigma\in\{+,-\}}\prob[\bigg]{F_\sigma - \E{F_\sigma} > \bigl((1-\alpha)\epsilon-c_\field\sqrt{\tfrac mn}\bigr)\gamma\norm{\lever_\modelSpace^\mu}_\weight}
        \\
        &\le 2\exp\Bigl(-\frac{2n\bigl((1-\alpha)\epsilon - c_\field\sqrt{\frac{m}{n}}\bigr)_+^2}{\norm{\lever_\modelSpace^\mu}_{\sqrt{\rho}}^2}\Bigr),
    \end{align*}
    where \(x_+ = \max\set{x,0}\) denotes the positive part of \(x\). Note that the negative case
    results in the vacuous bound \(\exp(-0) = 1\).
    Put together we thus have
    \begin{align*}
        &\prob[\Big]{\abs{\lebconst{\weight}{\linProj} - \lebconst{\weight}{\linProj_\mu}} > \epsilon \gamma\norm{\lever_\modelSpace^\mu}_\weight}
        \\
        &\le 2m \exp\Bigl(-g(\alpha\epsilon)\frac{n}{\norm{\lever_\modelSpace^\mu}_{\sqrt{\rho}}^2}\Bigr)
        + 2\exp\Bigl(-\frac{2n\bigl((1-\alpha)\epsilon - c_\field\sqrt{\frac{m}{n}}\bigr)_+^2}{\norm{\lever_\modelSpace^\mu}_{\sqrt{\rho}}^2}\Bigr).
    \intertext{
        with \(g(t) \coloneq c(\delta_t)\) as defined in \ref{step: (random to continuous) bound on gram distortion}. 
        Using \(g(\alpha \epsilon) \ge g(\alpha)\epsilon^2\) from Lemma \ref{lem: property of g}
        and joining the two terms we get
    }
        &\le
        2(m+1) \exp\Bigl(-\underbrace{\min\set[\Big]{g(\alpha), 2\Bigl(1-\alpha - c_\field \sqrt{\tfrac{m}{n\epsilon^2}}\Bigr)_+^2}}_{=h(\alpha, \frac{n\epsilon^2}{m})} \frac{n\epsilon^2}{\norm{\lever_\modelSpace^\mu}_{\sqrt{\rho}}^2}\Bigr)
    \end{align*}
    Ideally, we would maximize the rate function
    \[
        h(\alpha, r) \coloneq \min\set[\big]{g(\alpha), 2\bigl(1-\alpha - \tfrac{c_\field}{\sqrt{r}}\bigr)_+^2}
        \qquad \text{with}\qquad r \coloneq \tfrac{n\epsilon^2}{m}
    \]
    over \(\alpha \in (0,1)\). To avoid the second term being zero, which
    results in a vacuous bound, we need \(0<\alpha < 1
    -\frac{c_\field}{\sqrt{r}} \eqcolon a\). For this interval to not be empty, we
    need \(a>0\) and this requires \(r > c_\field^2\), which we will now assume
    without loss of generality since the case \(r\le c_\field^2\) results in a vacuous
    bound in the theorem statement of \(\prob{\dots} \le \exp(0) = 1\). To ensure \(\alpha < a\), we reparametrize
    \(\alpha = \theta a\) with \(\theta \in [0,1]\) to get
    \[
        (1-\alpha - \tfrac{c_\field}{\sqrt{r}})^2
        = (a- \theta a)^2 = a^2 (1-\theta)^2.
    \]
    Together with \(g(\alpha) = g(\theta a) \ge g(\theta)a^2\) using Lemma \ref{lem: property of g}, this implies
    \[
        h(\alpha, r) \ge a^2 \min\set[\big]{g(\theta), 2(1-\theta)^2} = a^2 \kappa(\theta).
    \]
    Note that applying Lemma \ref{lem: property of g} twice loses no power,
    since \(g(\alpha \epsilon) = g(\theta a \epsilon) \ge g(\theta) (a \epsilon)^2\).
    Here \(\kappa\) is the same rate function as in the pointwise case
    (Figure \ref{fig: bound optimization}). Choosing \(\theta=3/4\) again gives
    \(\kappa(\theta)>1/9\), as shown above, and yields the uniform bound
    \begin{equation}
        \label{eq: uniform leb constant concentration}    
        \prob[\Big]{\abs{\lebconst{\weight}{\linProj} - \lebconst{\weight}{\linProj_\mu}} > \epsilon \gamma\norm{\lever_\modelSpace^\mu}_\weight}
        \le 2(m+1) \exp\Bigl(- \frac{a^2}{9} \frac{n\epsilon^2}{\norm{\lever_\modelSpace^\mu}_{\sqrt{\rho}}^2}\Bigr),
    \end{equation}
    where we recall \(a^2 \coloneq (1- \frac{c_\field}{\sqrt{r}})_+^2\) and \(r\coloneq\frac{\epsilon^2n}{m}\) by definition with \(c_\real =2\) and \(c_\complex = 4\); the bound is trivial at \(\epsilon=0\).
\end{steps}
    \item \textbf{Reordering for a high-probability bound.} To get a high probability bound
    from Equation \eqref{eq: uniform leb constant concentration}, we set
    \[
        2(m+1) \exp\Bigl(- \frac{(1-\frac{c_\field}{\sqrt{r}})^2}{9} \frac{n\epsilon^2}{\norm{\lever_\modelSpace^\mu}_{\sqrt{\rho}}^2}\Bigr)
        \overset{!}= \delta,
    \]
    and reorder to get, up to the requirement that \(\epsilon\in[0,1]\), that
    \begin{equation}
        \label{eq: (leb const concentration) epsilon equation}    
        \epsilon^2 = \tfrac{9}{(1-\frac{c_\field}{\sqrt{r}})^2}
        \tfrac{\norm{\lever_\modelSpace^\mu}_{\sqrt{\rho}}^2}{n}
        \ln\bigl(2\tfrac{m+1}{\delta}\bigr) \overset{!}\in [0,1].
    \end{equation}
    The difficulty is that \(r\) itself is defined in terms of \(\epsilon\), which creates a circular definition.
    To skip the pain of solving this fixed point equation, we begin by postulating
    \[
        r \coloneq \Bigl(c_\field + \sqrt{9\ln(2\tfrac{m+1}{\delta}) \tfrac{\norm{\lever_\modelSpace^\mu}_{\sqrt{\rho}}^2}{m}}\Bigr)^2,
    \]
    which is not dependent on \(\epsilon\) such that we may take Equation
    \eqref{eq: (leb const concentration) epsilon equation} as definition. To see that
    this choice of \(r\) and \(\epsilon\) satisfies \(r = \frac{\epsilon^2n}{m}\)
    observe that
    \[
        \sqrt{r}(1-\tfrac{c_\field}{\sqrt{r}})
        = \sqrt{r} - c_\field
        \overset{\text{def.\ }r}= \sqrt{9\ln(2\tfrac{m+1}{\delta}) \tfrac{\norm{\lever_\modelSpace^\mu}_{\sqrt{\rho}}^2}{m}}
    \]
    implies
    \[
        r
        = \frac{9\ln(2\tfrac{m+1}{\delta}) }{(1-\tfrac{c_\field}{\sqrt{r}})^2}\frac{\norm{\lever_\modelSpace^\mu}_{\sqrt{\rho}}^2}{m}
        \overset{\text{\eqref{eq: (leb const concentration) epsilon equation}}}= \frac{\epsilon^2n}{m}.
    \]
    To get rid of \(r\) in \(\epsilon\)
    we define with \(c_\real = 2\) and \(c_\complex = 4\)
    \begin{equation}
        \label{eq: constant C_field,m definition}    
        C_{\field, m, \delta} \coloneq 3+\frac{c_\field}{\sqrt{\ln(2\frac{m+1}{\delta})}}
        =3\Bigl(1-\tfrac{c_\field}{c_\field + \sqrt{9\ln(2\frac{m+1}{\delta})}}\Bigr)^{-1}
        \ge 3(1-\tfrac{c_\field}{\sqrt{r}})^{-1}
    \end{equation}
    using \(\sqrt{r} \ge c_\field + \sqrt{9\ln(2\tfrac{m+1}{\delta})}\) due to
    \(\norm{\lever_\modelSpace^\mu}_{\sqrt{\rho}}^2 \ge m\) by Prop.~\ref{prop:
    leverage function bound on L2 projection} since \(\nu(\domain)=1\) such that \(\norm{\frac1{\sqrt{\rho}}}_\mu =1\).  The
    assumption \(\epsilon \le 1\) is therefore satisfied if
    \[
        \epsilon^2 \le C_{\field, m, \delta}^2 \tfrac{\norm{\lever_\modelSpace^\mu}_{\sqrt{\rho}}^2}{n} \ln(2\tfrac{m+1}{\delta}) \le 1,
    \]
    which yields the lower bound on \(n\). By definition of \(\epsilon\) we
    consequently have with probability at least \(1-\delta\) that
    \(\Gram_\mu\) is invertible and
    \[
        \abs{\lebconst{\weight}{\linProj} - \lebconst{\weight}{\linProj_\mu}}
        \le \epsilon \gamma\norm{\lever_\modelSpace^\mu}_\weight
        \le C_{\field,m, \delta} \gamma\tfrac{\norm{\lever_\modelSpace^\mu}_{\sqrt{\rho}}\norm{\lever_\modelSpace^\mu}_\weight}{\sqrt{n}} \sqrt{\ln(2\tfrac{m+1}{\delta})}.
    \]
    We have \(C_{\field, m, \delta}\to 3\) as \(m\to \infty\), which gives an
    asymptotic constant. For universal bounds observe that
    \(m\ge1\) and \(\delta\in(0,1)\) imply \(\ln(2\tfrac{m+1}{\delta})\ge\ln4\).
    With \(c_\real=2\) and \(c_\complex=4\) this gives the universal bounds
    \[
        C_{\field, m, \delta}\le 3+\frac{c_\field}{\sqrt{\ln4}}
        = \begin{cases}
            3+\frac{4}{\sqrt{\ln4}} = C_\complex\approx6.40
            & \field = \complex
            \\
            3+\frac{2}{\sqrt{\ln4}} = C_\real\approx4.70
            & \field = \real.
        \end{cases}
    \]
\end{steps}

\subsection{Proof of Theorem~\ref{thm: sharpness of lebesgue constant concentration}: Sharpness of Lebesgue constant concentration}

It suffices to prove the theorem for \(\field=\real\), since taking the complex span
of a real-valued basis preserves the Gram matrix and the reproducing kernels,
and hence the invertibility event and both Lebesgue constants.
We therefore assume \(\field=\real\) throughout the proof.

\subsubsection{Motivation of the construction}

The main obstruction to finding a lower bound is pruning the search space of possible
model spaces and measures. The following arguments show how this search space can be
reduced to end up with the construction we give in Remark~\ref{rem: sharpness construction}.

Assume we had constructed a measure \(\mu\) on a domain \(\domain\)
and model space \(\modelSpace\) with \(\mBasisVec=(\mBasis_1,\dots,\mBasis_m)\) an
orthonormal basis of \(\modelSpace\) with respect to \(L^2(\mu)\).
Then the reproducing kernel of \(\modelSpace\) with respect to \(\mu\) is given by
\[
    \reprK_{\modelSpace}^{\mu}(x,y)
    = \sum_{j=1}^m \mBasis_j(x)\overline{\mBasis_j(y)}
    = \scp{\mBasisVec(x)}{\mBasisVec(y)}.
\]
That is, the reproducing kernel is an inner product of the
feature vectors \(\mBasisVec(x)\) and \(\mBasisVec(y)\). And we can always push the entire example forward into the feature space
such that we can assume without loss of generality that
\(\mBasis_i(x) = x^{(i)}\) with \(x\in \field^m\). Indeed, if
the \(\mBasis_i\) are an ONB with respect to \(L^2(\mu)\), then
the coordinate maps are an ONB with respect to the pushforward measure
\(\tilde{\mu} \coloneq \mBasisVec\# \mu\)
on \(\tilde{\domain} \coloneq \mBasisVec(\domain) \subseteq \field^m\)
as we have
\[
    \int x^{(i)}\overline{x^{(j)}}\,d\tilde{\mu}(x)
    = \int \mBasis_i(y)\overline{\mBasis_j(y)}\,d\mu(y)
    = \delta_{ij}.
\]
And the Lebesgue constant remains the same in the pushforward space, since
\[
    \lebconst{1}{\linProj_\mu}
    = \sup_{x\in\domain} \int \abs{\reprK_{\modelSpace}^{\mu}(x,y)}\,d\mu(y)
    = \sup_{z\in\mBasisVec(\domain)} \int \abs{\scp{z}{\mBasisVec(y)}}\,d\mu(y)
    = \sup_{z\in\tilde{\domain}} \int \abs{\scp{z}{y}}\,d\tilde{\mu}(y).
\]
Similarly all the samples translate. So if we want to find a counterexample to
prove a lower bound on the Lebesgue constant it is enough to concentrate on
\[
    \domain \subseteq \field^m, \quad
    \modelSpace = \Span\set{x\mapsto x^{(j)} : j=1,\dots,m},
\]
and measures \(\mu\) such that the coordinate functions are orthonormal.
For the coordinate functions to be orthonormal we necessarily need
\[
    \int \abs{x^{(i)}}^2 \,d\mu(x) = 1
    \implies \int \abs{x}_2^2 \,d\mu(x) = m.
\]
Since we assume \(\rho\equiv 1\), \(\mu\) is a probability measure.
And since
\[
    \lever_\modelSpace^\mu(x)^2
    =\reprK_\modelSpace^\mu(x,x)=\abs{x}_2^2,
\]
constant leverage forces \(\domain\subseteq\sqrt{m}\sphere[m-1]\) such that
\(\lever_\modelSpace^\mu(x)=\sqrt{m}\).

For a good counterexample, we want the regression Lebesgue constant to be as far away
from the population Lebesgue constant as possible. For this we maximize two things: First, the
Lebesgue constant itself such that relative fluctuations cause large absolute
fluctuations, and second, the diagonal fluctuations of the empirical Gram matrix. We
focus on the diagonal to make the analysis more tractable. Observe that if
we input a basis vector on \(\sphere[m-1]\) in the Lebesgue function, we have
\[
    \lebfun{1}{\linProj_\mu}{\sqrt{m}\,e_j}
    = \int \abs{\scp{\sqrt{m}\,e_j}{y}} d\mu(y)
    = \sqrt{m}\int \abs{y^{(j)}} d\mu(y)
    \overset{\text{C.S.}}\le \sqrt{m}\underbrace{\Bigl(\int \abs{y^{(j)}}^2\,d\mu(y)\Bigr)^{\frac12}}_{=1}.
\]
where we use the Cauchy-Schwarz inequality in the last step. Observe that equality
requires \(\abs{y^{(j)}}=1\) almost surely. This motivates the choice of the uniform distribution
\(\muCube\) on the cube corners \(\domainCube = \set{-1,1}^m\).
For the fluctuations of the diagonal entries of the empirical Gram matrix
observe
\begin{equation}
    \label{eq: diagonal gram matrix entries}    
    \Gram_{jj}=\frac1n\sum_{i=1}^n\abs{x_i^{(j)}}^2.
\end{equation}
The size of the fluctuations are therefore governed by fourth moments. On the
sphere of radius \(\sqrt{m}\),
\(\abs{x^{(j)}}^4\le m\abs{x^{(j)}}^2\), so
\[
    \var{\Gram_{jj}}
    =\frac1n\left(\int\abs{x^{(j)}}^4\,d\mu(x)-1\right)
    \le\frac{m-1}{n}.
\]
Equality requires \(\abs{x^{(j)}}^4 = m \abs{x^{(j)}}^2\) almost surely and thus \(\abs{x^{(j)}}^2\in\set{0,m}\) almost surely.
Requiring this for every coordinate, together with
\(\sum_j\abs{x^{(j)}}^2=m\), leads to exactly one nonzero coordinate:
the axis points
\[
    \domainAxis=\set{\pm\sqrt{m}\,e_j:1\le j\le m}.
\]
Observe that at the cube corner points, the diagonal gram matrix entries in \eqref{eq: diagonal gram matrix entries}
are always exactly \(1\). We can therefore only use the diagonal Gram fluctuations
at the axis points. To cause a fluctuation of the Lebesgue constant, which
is the maximum of the Lebesgue function, we thus need the maximum to be attained
at the axis points. This will force a restriction on the mixture probabilities
that will eventually lead to the choice of \(1/6\) and \(5/6\) for the mixture
probabilities.

\subsubsection{Use of the construction for the proof}

We use the construction in Remark~\ref{rem: sharpness construction} motivated in
the previous section, except that we allow a general mixture
\[
    \mu = \alpha \muAxis + (1-\alpha) \muCube.
\]
We will see that the choice \(\alpha=1/6\) is almost optimal.
All constants denoted by \(c,C>0\) below are absolute; their values may
be decreased or increased, respectively, when necessary.

\begin{steps}
    \item \textbf{Population kernel and Lebesgue constant.}
    The component measures \(\muAxis=\unif{\domainAxis}\) and \(\muCube=\unif{\domainCube}\) in \(\mu\) satisfy
    \[
        \int xx^\top\,d\muAxis(x)
        =
        \int xx^\top\,d\muCube(x)
        =\identity.
    \]
    Consequently, the same holds true for the mixture \(\mu\) and the coordinate functions form an
    \(L^2(\mu)\)-orthonormal basis of \(\modelSpace\). The basis
    representation of the reproducing kernel \eqref{eq: repr. kernel basis representation} then implies
    \[
        \reprK_{\modelSpace}^{\mu}(x,y)=x^\top y,
        \quad\text{and}\quad
        \lever_{\modelSpace}^{\mu}(x)=\sqrt{m}
        \quad(x\in\domain\subseteq \sqrt{m}\sphere[m-1]).
    \]
    Direct integration gives for each axis point \(\pm\sqrt{m}\,e_j\in\domainAxis\) 
    \begin{align*}
        \lebfun{1}{\linProj_{\mu}}{\pm\sqrt{m}\,e_j}
        \overset{\text{Def.~\ref{def: lebesgue function and constant of L2 projection}}}&= \int \abs{\reprK_{\modelSpace}^{\mu}(\pm\sqrt{m}\,e_j,y)}\,d\mu(y)
        \\
        &= \sqrt{m} \Bigl(
            \alpha\underbrace{\int \abs{y_j}\,d\muAxis(y)}_{=\frac{\sqrt{m}}m}
            + (1-\alpha)\underbrace{\int \abs{y_j}\,d\muCube(y)}_{=1}\Bigr)
        =\alpha+(1-\alpha)\sqrt{m}.
    \end{align*}
    Recall that the cube corners were selected to maximize the Lebesgue function,
    which increases as we increase the weight
    \((1-\alpha)\) of the cube measure.
    At a cube point \(r\in\domainCube\) with \(r^{(i)} \in\set{\pm 1}\), the same approach yields
    \[
        \lebfun{1}{\linProj_{\mu}}{r}
        =\alpha\sqrt{m}+(1-\alpha)\E{\abs{S_m}},
        \qquad S_m=\sum_{j=1}^m R_j,
    \]
    where \(R_1,\dots,R_m\) are independent Rademacher variables.
    The central limit theorem and uniform integrability, using
    \(\E{S_m^2/m}=1\), imply
    \[
        \frac{\E{\abs{S_m}}}{\sqrt{m}}
        \longrightarrow \E{\abs{\normal{0,1}}}= \sqrt{\frac2\pi}.
    \]
    To exploit the diagonal fluctuations of the Gram matrix, we need the maximum
    of the Lebesgue function to be attained at the axis points, that is asymptotically
    \[
        \alpha+(1-\alpha)\sqrt{m}
        > \sqrt{m}\Bigl(\alpha+(1-\alpha) \sqrt{\tfrac{2}{\pi}}\Bigr)
    \]
    Asymptotically, as \(m\to \infty\), this requires \(\alpha \le \alpha^*\) with
    \[
        \tfrac16 < \alpha^* \coloneq \tfrac{1-\sqrt{2/\pi}}{2-\sqrt{2/\pi}} \approx \tfrac16
    \]
    and \(\alpha < \alpha^*\) is sufficient. The value \(\alpha=1/6\) is therefore
    essentially the largest value of \(\alpha\) where the
    Lebesgue function at the axis points is larger than the Lebesgue function at the cube points.
    We want to maximize \(\alpha\) under this constraint, because the axis points
    cause the fluctuations in the Gram matrix. Increasing their share therefore
    increases the fluctuations on the diagonal. With the choice \(\alpha=1/6\)
    we have for all sufficiently large \(m\) and
    \(r\in \domainCube\) using \(\sqrt{2/\pi} < 4/5\)
    \[
        \lebfun{1}{\linProj_{\mu}}{r}
        < \sqrt{m}\Bigl(\frac16+\frac{\cancel{5}}6 \frac{4}{\cancel{5}}\Bigr)
        = \frac{5}6 \sqrt{m} \le \lebfun{1}{\linProj_{\mu}}{\pm\sqrt{m}\,e_j}.
    \]
    For \(\alpha=1/6\) and sufficiently large \(m\), the maximum of the Lebesgue function is therefore attained at the axis points
    and the population Lebesgue constant is given by
    \begin{equation}
        \label{eq: sharpness population constant}
        \lebconst{1}{\linProj_{\mu}}
        = \lebfun{1}{\linProj_{\mu}}{\pm\sqrt{m}\,e_j} =\tfrac16+\tfrac56\sqrt{m}.
    \end{equation}

    \item \textbf{Lower bound on the Lebesgue constant of regression.}
    For the counterexample it does not matter if the Lebesgue constant of regression fluctuates above or below
    the population Lebesgue constant. We will focus on the fluctuations above
    and obtain a lower bound on the Lebesgue constant of regression.

    Since the
    population Lebesgue constant is attained at the axis points, it is intuitive
    that the Lebesgue constant of regression is also attained at these points. We will
    not prove this, but this intuition implies the Lebesgue function at the axis points is a natural lower bound.
    This yields
    \[
        \lebconst{1}{\linProj_{\mu_n}}
        \ge \lebfun{1}{\linProj_{\mu_n}}{\sqrt{m}\,e_j}
        = \int \abs{\reprK_\modelSpace^{\mu_n}(\sqrt{m}\,e_j,y)}\,d\mu_n(y)
        \ge \abs{\linProj_{\mu_n}f(\sqrt{m}\,e_j)}
    \]
    for all \(f\in L^2(\mu_n)\) with \(\norm{f}_\infty\le 1\), where the last
    inequality uses the variational definition of the Lebesgue function (Lemma~\ref{lem: general Lebesgue function}).
    The choice of \(f(y) = \sgn(\reprK_\modelSpace^{\mu_n}(\sqrt{m}\,e_j,y))\)
    would turn the last inequality into an equality in view of \eqref{eq: L2 orth proj, reproducing kernel representation}.
    However this choice of \(f\) depends on the sample. As a proxy we
    will instead choose the sign of the population kernel
    \[
        f_j(y)\coloneq
        \sgn\bigl(\reprK_\modelSpace^\mu(\sqrt{m}\,e_j,y)\bigr)
        =
        \begin{cases}
            \pm\ind*{j=\ell}, & y=\pm\sqrt{m}\,e_\ell,\\
            y^{(j)}, & y\in\domainCube,
        \end{cases}
    \]
    with \(\sgn(0)=0\).
    This gives \(\norm{f_j}_\infty=1\) and we have by the kernel representation of \(\linProj_{\mu_n}\) in \eqref{eq: L2 orth proj, reproducing kernel representation}
    and the representation of the empirical kernel
    \(\reprK_\modelSpace^{\mu_n}(x,y)=x^\top \Gram^{-1}y\) from \eqref{eq: empirical reproducing kernel representation} that
    \begin{align}
        \label{eq: regression projection representation at axis point}
        \linProj_{\mu_n}f_j(\sqrt{m}\,e_j)
        \overset{\eqref{eq: L2 orth proj, reproducing kernel representation}}&=\frac1n\sum_{i=1}^n \reprK_\modelSpace^{\mu_n}(\sqrt{m}\,e_j,x_i)f_j(x_i)
        \\
        \nonumber
        \overset{\eqref{eq: empirical reproducing kernel representation}}&=\frac1n\sum_{i=1}^n \sqrt{m}\,e_j^\top \Gram^{-1}x_i f_j(x_i)
        =\sqrt{m}\,e_j^\top \Gram^{-1}\frac1n\sum_{i=1}^n x_i f_j(x_i).
    \end{align}
    Observe that for \(x_i\in \domainCube\) we have \(f_j(x_i)= x_i^{(j)} = x_i^\top e_j\).
    In the following we will pretend that this equality holds for all \(x_i\) and
    fix the error for the axis points. This gives
    \begin{align*}
        x_i f_j(x_i)
        &= x_i x_i^\top e_j
        - \bigl(x_i x_i^\top e_j - x_i f_j(x_i)\bigr)\ind{x_i \in \domainAxis}
        \\
        &= x_i x_i^\top e_j - \bigl(m e_j - \sqrt{m} e_j\bigr)\ind{x_i \in \set{\pm\sqrt{m}\,e_j}}
    \end{align*}
    To average over \(i\) we define the following summary statistics
    \begin{equation}
        \label{eq: occupancy statistics}
        q_j=\frac1n\sum_{i=1}^n
        \ind{x_i\in\set{\pm\sqrt{m}\,e_j}},
        \qquad \text{and} \qquad
        Q=\sum_{j=1}^m q_j.
    \end{equation}
    Here \(Q=\mu_n(\domainAxis)\) is the fraction of axis observations and
    \(q_j\) the fraction of observations in the \(j\)-th axis direction. The
    Gram matrix in the coordinate basis is then given by
    \begin{equation}
        \label{eq: gram matrix in terms of occupancy statistics}    
        \Gram=\frac1n\sum_{i=1}^n x_i x_i^\top,
        \qquad
        \Gram_{jj}=\underbrace{1-Q}_{\text{cube}}+\underbrace{mq_j}_{\text{axis}}.
    \end{equation}
    For the calculation of \(\Gram_{jj}\) we use that \((x_ix_i^\top)_{jj} =1\) if \(x_i\in \domainCube\) and
    \((x_ix_i^\top)_{jj} = m\) if \(x_i = \pm \sqrt{m}e_j\in \domainAxis\).
    The definition of the Gram matrix \(\Gram\) and \(q_j\) with the representation of \(x_i f_j(x_i)\) above then gives
    \[
        \frac1n\sum_{i=1}^n x_i f_j(x_i)
        =\Gram e_j-(m-\sqrt{m})q_j e_j.
    \]
    Recombined with \eqref{eq: regression projection representation at axis point} and our lower bound
    on the Lebesgue constant of regression, we thus have on the event that \(\Gram\) is invertible
    \[
        \lebconst{1}{\linProj_{\mu_n}}
        \ge\linProj_{\mu_n}f_j(\sqrt{m}\,e_j)
        =\sqrt{m}-m(\sqrt{m}-1)q_j(\Gram^{-1})_{jj}.
    \]
    Since this bound holds for all \(j\), we may take the maximum. 
    The population Lebesgue constant 
    from the previous step may be rewritten into the same form
    \(\E{q_j}=\frac1{6m}\)
    \[
        \lebconst{1}{\linProj_{\mu}}
        =\tfrac16+\tfrac56\sqrt{m}
        =\sqrt{m}-\tfrac{\sqrt{m}-1}6
        =\sqrt{m}-m(\sqrt{m}-1)\E{q_j}.
    \]
    Combined we then obtain
    \begin{equation}
        \label{eq: sharpness empirical lower bound}
        \lebconst{1}{\linProj_{\mu_n}}
        -\lebconst{1}{\linProj_{\mu}}
        \ge m(\sqrt{m}-1)
        \max_{1\le j\le m}\bigl(\E{q_j}-q_j(\Gram^{-1})_{jj}\bigr).
    \end{equation}

    \item \textbf{The leading order fluctuations are the occupancy deficits.}
    In this step we will see that the leading order fluctuations in the Gram matrix \(\Gram\),
    its inverse \(\Gram^{-1}\) and also in the term in \eqref{eq: sharpness empirical lower bound}
    are the occupancy deficits \(\E{q_j}-q_j\).
    To see this, recall that \(\E{\Gram} = \identity\) such that its fluctuations are given
    by \(E=\identity - \Gram\) and
    \begin{equation}
        \label{eq: gram fluctuation expansion}
        E_{jj}
        = 1-\Gram_{jj}
        \overset{\eqref{eq: gram matrix in terms of occupancy statistics}}=
        Q-mq_j
        = m\Bigl((\tfrac1mQ-\E{\tfrac1mQ}) + (\E{q_j}-q_j)\Bigr).
    \end{equation}
    Since the average \(\frac1m Q\) fluctuates less than the individual \(q_j\) summed up in \(Q\), it is
    now clear why the fluctuations of the occupancy deficits dominate \(\Gram_{jj}\).
    To see the same for the diagonal of the inverse, consider the Neumann expansion
    \[
        \Gram^{-1}=(\identity-E)^{-1}
        =\identity+E+E^2+\cdots
        \qquad\text{if }\opnorm{E}_2<1.
    \]
    To cut this expansion off rigorously we use the exact identity
    \[
        \Gram^{-1}=\identity+E+E^2\Gram^{-1},
        \qquad
        (\Gram^{-1})_{jj}=1+E_{jj}+(E^2\Gram^{-1})_{jj}.
    \]
    Consequently, we have for the fluctuations in \eqref{eq: sharpness empirical lower bound}
    \begin{align}
        \nonumber
        \E{q_j}-q_j(\Gram^{-1})_{jj}
        &= \E{q_j}-q_j - q_jE_{jj} -q_j(E^2\Gram^{-1})_{jj}
        \\ \nonumber
        &= (\E{q_j}-q_j)-\underbrace{\E{q_j}}_{=\frac1{6m}} E_{jj}
        + \underbrace{(\E{q_j}-q_j) E_{jj} -q_j(E^2\Gram^{-1})_{jj}}_{\eqcolon \quadraticRemainder_j}
        \\ \label{eq: sharpness, fluctuation decomposition}
        \overset{\eqref{eq: gram fluctuation expansion}}&=\tfrac56(\E{q_j}-q_j)-\underbrace{\tfrac1{6m}(Q-\E{Q})}_{\eqcolon \massRemainder}
        + \quadraticRemainder_j.
    \end{align}
    We will use \(\tfrac56\max_j (\E{q_j}-q_j)\) for the lower bound 
    of order \(\bigO(\sqrt{\frac{t}{mn}})\)
    and control \(\massRemainder\) and \(\quadraticRemainder_j\) in absolute
    value as errors. The off-diagonal Gram fluctuations enter only through
    \(\quadraticRemainder_j\).

    \begin{lemma}[Control of the residual terms]
        \label{lem: sharpness error control}
        There exists an absolute constant \(C>0\) such that for \(\delta \in
        (0,1)\) and \(n\ge 12mt\) with \(t=\ln(2\frac{m+1}\delta)\), we have
        with probability at least \(1-\delta\) that \(\Gram\) is invertible and
        \[
            \abs{\massRemainder} + \max_{1\le j\le m}\abs{\quadraticRemainder_j}
            \le C\Bigl(\frac1m\sqrt{\frac{t}{n}}+\frac{t}{n}\Bigr)
        \]
    \end{lemma}
    \begin{remark}
        Observe that for \(m \to \infty\) and \(\frac{n}{mt} \to \infty\) we have
        \[
            \Bigl(\tfrac1m\sqrt{\tfrac{t}{n}}+\tfrac{t}{n}\Bigr)
            \in \smallo\Bigl(\sqrt{\tfrac{t}{mn}}\Bigr).
        \]
        The leading order fluctuations will be of order \(\sqrt{\frac{t}{mn}}\)
        and the residual terms are therefore negligible in comparison.
    \end{remark}
    \begin{proof}
    Since \(Q=\frac1n\sum_{i=1}^n\ind*{x_i\in\domainAxis}\) defined in \eqref{eq: occupancy statistics} is an
    average of independent bounded variables, Hoeffding's inequality
    \citep[Thm.~2]{hoeffdingProbabilityInequalitiesSums1963} gives
    \[
        \prob[\Big]{\abs{Q-\E{Q}}>\sqrt{\tfrac{t}{2n}}}
        \le2e^{-t}.
    \]
    Since \(\norm{\lever_\modelSpace^\mu}_\infty^2=m\) and \(\rho=\weight\equiv 1\), Lemma~\ref{lem: gram concentration} gives
    using \(c(\epsilon) \ge \frac13 \epsilon^2\) and \(\opnorm{E}_2 = \opnorm{\identity - \Gram}_2\)
    \[
       \prob{\opnorm{E}_2>\epsilon}
        \le 2m \exp\bigl(-\tfrac{n}{3m} \epsilon^2\bigr).
    \]
    Due to the choice of \(n\ge 12mt\) we have that \(\epsilon\coloneq \sqrt{\frac{3mt}{n}} \le \frac12\). For this choice of \(\epsilon\) 
    we have by a union bound
    \[
        \prob[\Big]{\opnorm{E}_2\le \sqrt{\tfrac{3mt}{n}}, \abs{Q-\E{Q}}\le \sqrt{\tfrac{t}{2n}}}
        \ge 1 - 2(m+1)e^{-t} = 1 - \delta.
    \]
    In the last equation we used the choice of \(t= \ln\bigl(2\tfrac{m+1}{\delta}\bigr)\).
    This implies that on this probability at least \(1-\delta\) event
    \begin{equation}
        \label{eq: sharpness bound on mass remainder}
        \abs{\massRemainder} = \tfrac1{6m}\abs{Q-\E{Q}} \le \tfrac1{6m}\sqrt{\tfrac{t}{2n}}.
    \end{equation}
    And on the same event we also have
    by \eqref{eq: gram fluctuation expansion}
    \[
        \abs{(\E{q_j}-q_j)}
        \overset{\eqref{eq: gram fluctuation expansion}}\le \frac{\abs{Q-\E{Q}} + \abs{E_{jj}}}{m}
        \le \frac{\abs{Q-\E{Q}} + \opnorm{E}_2}m
        \le \underbrace{\bigl(\tfrac1{\sqrt{2m}} + \sqrt{3}\bigr)}_{\le \sqrt{\frac12} + \sqrt{3}\le C} \sqrt{\frac{t}{mn}}
    \]
    In the following \(C\) is some absolute positive constant that may be different in every instance.
    Since \(\E{q_j}=\frac1{6m}\) and \(n\ge12mt\), we also
    have \(q_j\le \frac{C}m\) for all \(j\). The error terms \(\quadraticRemainder_j\) therefore satisfy for all \(j\)
    \begin{equation}
        \label{eq: sharpness bound on quadratic remainder}
        \abs{\quadraticRemainder_j}
        \le\underbrace{\abs[\big]{(\E{q_j}-q_j)}}_{\le C\sqrt{\frac{t}{mn}}}\underbrace{\opnorm{E}_2}_{\le \sqrt{\frac{3mt}{n}}}
        + \underbrace{q_j}_{\le \frac{C}m}\,\underbrace{\opnorm{E}_2^2}_{\le \frac{3mt}n}\underbrace{\opnorm{\Gram^{-1}}_2}_{\le 2}
        \le C\frac{t}{n}.
    \end{equation}
    Here we used that \(\opnorm{\identity-\Gram}_2 = \opnorm{E}_2\le 1/2\) due to \(n\ge 12mt\) such that  \(\Gram\) is invertible
    with \(\opnorm{\Gram^{-1}}_2\le2\) by Lemma~\ref{lem: bounds on inverse gram
    matrix}. Since this bound holds for all \(j\) on the same event, the
    combination of \eqref{eq: sharpness bound on mass remainder} and \eqref{eq: sharpness
    bound on quadratic remainder} implies the claimed bound.
    \end{proof}

    \begin{lemma}[An axis direction is sufficiently undersampled]
        \label{lem: sharpness occupancy deficit}
        For every \(\eta\in(0,1/4)\), there exist \(M_\eta\ge2\) and
        \(C_\eta>0\) such that, for all integers \(m>M_\eta\),
        \(\delta\in(0,1/4]\), and integers \(n>C_\eta mt\), with
        \(t=\ln\bigl(2\tfrac{m+1}{\delta}\bigr)\),
        \begin{equation}
            \label{eq: sharpness occupancy deficit}
            \prob[\Big]{\max_{1\le j\le m}(\E{q_j}-q_j)
            \ge(1-\eta)\sqrt{\frac{t}{3mn}}}\ge2\delta.
        \end{equation}
    \end{lemma}
    \begin{proof}
        Using \(p\coloneq\E{q_j}=\frac1{6m}\), the event in \eqref{eq: sharpness occupancy deficit} is equivalent to
        \begin{equation}
            \label{eq: def h} 
            \min_{1\le j\le m} nq_j
            \le h \coloneq \bigl(np-(1-\eta)\sqrt{2npt}\bigr).
        \end{equation}
        To get rid of the minimum, we observe that this is further equivalent to \(Z>0\) for
        \[
            Z \coloneq \sum_{j=1}^m \ind*{nq_j\le h}
        \]
        In the following, we will show two things: First, that \(\var{Z} \le \E{Z}\), see \eqref{eq: variance bound by expectation},
        and second, that \(\E{Z} \ge 4\delta\), see \eqref{eq: expectation lower bound}.
        The Paley--Zygmund inequality
        \citep[e.g.][Lemma~5.1]{kallenbergFoundationsModernProbability2021}
        then implies the claimed probability bound
        \[
            \prob{Z>0}
            \overset{\text{P.Z.}}\ge\frac{\E{Z}^2}{\E{Z^2}}
            =\frac{\E{Z}^2}{\var{Z}+\E{Z}^2}
            \overset{\eqref{eq: variance bound by expectation}}\ge\frac{\E{Z}}{1+\E{Z}}
            \overset{\eqref{eq: expectation lower bound}}\ge\frac{4\delta}{1+4\delta}
            \overset{\delta \le \frac14}\ge2\delta.
        \]
    \begin{steps}
        \item \textbf{Variance bound by expectation.}
        Observe that together with the cube count \(n(1-Q)\), the counts
        \(nq_1,\ldots,nq_m\) form a multinomial vector as \(nq_j=\sum_{i=1}^n \ind{x_i \in \set{\pm \sqrt{m}e_j}}\)
        and \(n(1-Q)\) counts the remaining points in \(\domainCube\).
        The \(nq_j\) are therefore
        `negatively associated'
        \citep[Sec.~3.1(a)]{joag-devNegativeAssociationRandom1983}.
        By their Definition~2.1 this gives
        \(\cov{f(nq_j)}{g(nq_k)}\le0\) for \(j\ne k\) whenever \(f,g\) are
        \emph{non-decreasing}. Bilinearity of the covariance allows us to apply
        this to the \emph{non-increasing} functions \(f(u)=g(u)=\ind*{u\le h}\)
        by considering \(-f\) and \(-g\). Expanding the variance of \(Z= \sum_{j=1}^m \ind{nq_j\le h}\) we obtain 
        \begin{align}
            \nonumber
            \var{Z}
            &=\sum_{j=1}^m\var{\ind{nq_j\le h}}
            +2\sum_{1\le j<k\le m}\underbrace{\cov{\ind{nq_j\le h}}{\ind{nq_k\le h}}}_{\le 0}
            \\[-1ex]
            \label{eq: variance bound by expectation}
            &\le\sum_{j=1}^m\bigl(\E{\ind{nq_j\le h}^2}\underbrace{-\E{\ind{nq_j\le h}}^2}_{\le 0}\bigr)
            \le\sum_{j=1}^m\E{\ind{nq_j\le h}}
            =\E{Z}.
        \end{align}
        \item \textbf{Lower bound on the expectation.} Observe that
        \(\E{Z} = m\prob{nq_j\le h}\) for any \(j\) as the \(nq_j\) are identically
        Binomially distributed. Specifically, \(nq_j\sim \binomial{n}{p}\), where we recall
        \(p=\E{q_j}=\frac1{6m}\). Naturally, a lower bound simply requires
        the use of existing large deviation bounds for the binomial distribution.
        The one we will use is by \citep[Theorem 1]{zubkovCompleteProofUniversal2013}
        resulting in
        \begin{equation}
            \label{eq: sharpness binomial lower bound}    
            \prob{nq_j\le h}
            \overset{nq_j \in \integer}= \prob{nq_j\le \floor{h}}
            \ge \Phi\biggl(\sgn\bigl(\tfrac{\floor{h}}{n}-p\bigr)\sqrt{2n\KLDiv[\big]{\tfrac{\floor{h}}{n}}{p}}\biggr),
        \end{equation}
        where \(\Phi(x) = \int_{-\infty}^x \frac{1}{\sqrt{2\pi}} e^{-u^2/2}\,du\) is the standard normal distribution function and
        \[
            \KLDiv{u}{p}\coloneq u\ln\tfrac{u}{p}+(1-u)\ln\tfrac{1-u}{1-p}
        \]
        is the Kullback--Leibler divergence between two Bernoulli distributions with parameters \(u, p\in [0,1]\).
        For the application of this bound we need to ensure that \(\floor{h} \ge 1\). However this
        is satisfied for \(C_\eta \ge 6\cdot8\) as this implies \(np \ge 8t\) using \(p=\frac1{6m}\) and therefore
        \[
            h = np-(1-\eta)\sqrt{2npt}
            \ge 8t - \sqrt{16t^2}
            = 4t
            \ge 4,
        \]
        using \(t = \ln(2\frac{m+1}{\delta}) \ge \ln(4) \ge 1\).
        We therefore have \(1\le \floor{h} \le h < np\), where the upper bound follows immediately
        from the definition and implies \(u\coloneq
        \frac{\floor{h}}{n} < p\).
        Using the mean-value remainder of the Taylor expansion of \(\KLDiv{u}{p}\)
        around \(u=p\) yields for some \(\xi\in [u, p]\)
        \[
            \KLDiv{u}{p}
            = \frac{\partial_u^2 \KLDiv{\xi}{p}}2(p-u)^2
            = \frac{(p-u)^2}{2\xi(1-\xi)}
            \le \frac{(p-u)^2}{2u(1-p)}.
        \]
        Consequently, we have for \(u=\frac{\floor{h}}{n} < p\)
        \begin{equation}
            \label{eq: sharpness KL bound}    
            n\KLDiv{\tfrac{\floor{h}}{n}}{p}
            \le \frac{(np - \floor{h})^2}{2\floor{h}(1-p)}
            = \underbrace{\frac{(np - \floor{h})^2}{2npt}}_{\to (1-\eta)^2}
            \underbrace{\frac{np}{\floor{h}}}_{\to 1}
            \underbrace{\frac1{1-p}}_{\to 1} t
            \overset{(*)}\le (1-\eta)t.
        \end{equation}
        The last inequality \((*)\) still needs justification. In essence, we use \((1-\eta)^2 < 1-\eta\) 
        and the assumptions \(n \ge C_\eta mt\) and \(m \ge M_\eta\) for
        some constants \(C_\eta, M_\eta > 0\). This will ensure the three
        factors are close enough to \((1-\eta)^2\) that the bound
        holds. Indeed, let \(\epsilon \coloneq h - \floor{h} \in [0,1)\), then
        \begin{align*}
            \frac{(np - \floor{h})^2}{2npt}
            \overset{\eqref{eq: def h}}= \frac{((1-\eta)\sqrt{2npt} + \epsilon)^2}{2npt}
            = ((1-\eta)+ \tfrac{\epsilon}{\sqrt{2npt}})^2
            \le \bigl(1-\eta + \sqrt{\tfrac3{C_\eta}}\bigr)^2,
        \end{align*}
        where the last inequality uses \(p=\frac1{6m}\) and \(npt \ge \frac{n}{6m} \ge C_\eta/6\) using \(t\ge 1\).
        A sufficiently large choice of \(C_\eta\) gets us arbitrarily close to \((1-\eta)^2\).
        Similarly, we have
        \[
            \frac{np}{\floor{h}}
            = \frac{np}{np-(1-\eta)\sqrt{2npt}-\epsilon}
            \le \frac1{1-(1-\eta)\sqrt{\frac{2t}{np}}-\frac1{np}}
            \le \frac1{1-(1-\eta)\sqrt{\frac{12}{C_\eta}} - \frac{6}{C_\eta}}
        \]
        where the last inequality uses \(n \ge C_\eta mt\) for \(\frac{t}{np} \le \frac6{C_\eta}\) and \(np \ge \frac{C_\eta}{6}t \ge \frac{C_\eta}{6}\) using \(t\ge 1\).
        Again a sufficiently large choice of \(C_\eta\) gets us arbitrarily close to \(1\).
        Finally, we have
        \[
            \tfrac1{1-p}
            = \tfrac{1}{1-1/(6m)}
            \le \tfrac{1}{1-1/(6M_\eta)}
        \]
        using \(m\ge M_\eta\) and a sufficiently large choice of \(M_\eta\) gets us arbitrarily close to \(1\).
        Put together, this justifies for sufficiently large selections of \(C_\eta\) and \(M_\eta\)
        only depending on \(\eta\) that \((*)\) in \eqref{eq: sharpness KL bound} holds.

        Using \(\frac{\floor{h}}n < p\) to determine that the sign in \eqref{eq: sharpness binomial lower bound} is negative,
        we obtain by monotonicity of \(\Phi\) and \eqref{eq: sharpness KL bound} that
        \begin{equation}
            \label{eq: sharpness occupancy deficit lower bound} 
            \prob{nq_j\le h}
            \overset{\eqref{eq: sharpness binomial lower bound}}\ge
            \Phi\Bigl(-\sqrt{2n\KLDiv[\big]{\tfrac{\floor{h}}{n}}{p}}\Bigr)
            \overset{\eqref{eq: sharpness KL bound}}\ge
            \Phi(-\sqrt{2(1-\eta)t})
        \end{equation}
        Now we use a standard tail bound for the Gaussian distribution \citep[Prop.~2.1.2]{vershyninHighDimensionalProbabilityIntroduction2018},
        \begin{equation}
            \label{eq: sharpness gaussian tail bound} 
            \Phi(-u)
            = 1-\Phi(u) \ge \Bigl(\frac1u - \frac1{u^3}\Bigr) \frac1{\sqrt{2\pi}}e^{-\frac{u^2}2}
            \ge \frac{1}{2u\sqrt{2\pi}} e^{-\frac{u^2}2},
        \end{equation}
        where the last inequality requires \(u \ge \sqrt{2}\), which
        implies \(u^2 - 1 \ge u^2/2\) and therefore \(\frac1{u} - \frac1{u^3} \ge \frac1{2u}\).
        This is satisfied for \(u=\sqrt{2(1-\eta)t}\) if \(t = \ln(2\frac{m+1}{\delta}) \ge 1/(1-\eta)\).
        Using \(\delta\le 1\), this is satisfied for all sufficiently large \(m\) depending only on \(\eta\)
        such that an adjustment of \(M_\eta\) ensures this is true.
        Using \eqref{eq: sharpness gaussian tail bound} for \eqref{eq: sharpness occupancy deficit lower bound} therefore gives
        \[
            \prob{nq_j\le h}
            \ge \frac{1}{2\sqrt{2(1-\eta)t}\sqrt{2\pi}} e^{-(1-\eta)t}
            = \frac{c}{\sqrt{t}} e^{-t} e^{\eta t}
            \ge \frac{c\delta}{m\sqrt{t}} e^{\eta t},
        \]
        where the constant \(c>0\) only depends on \(\eta\) and may change from instance to instance.
        Consequently, we have
        \begin{equation}
            \label{eq: expectation lower bound}    
            \E{Z} = m\prob{nq_j\le h}
            \ge\tfrac{c\delta}{\sqrt{t}}e^{\eta t}
            \ge4\delta,
        \end{equation}
        where the last equation holds uniformly in \(\delta\) for \(m \ge M_\eta\), with \(M_\eta\) chosen
        sufficiently large, as \(t=\ln(2\frac{m+1}{\delta})\) grows with \(m\)
        and therefore \(t^{-1/2}e^{\eta t}\to\infty\) as \(m\to\infty\).
        This proves the lower bound for all sufficiently large \(m\).
        \qedhere
    \end{steps}
    \end{proof}

    \item \textbf{Assembly and choice of constants.}
    Due to the mix of `for all' and `exists' quantifiers in the Theorem statement, the
    order in which we introduce the constants is important. To make this easy to check,
    we follow the order of the quantifiers in the statement of the theorem precisely.
    First, we choose \(\varepsilon \in (0, \frac{5}{6\sqrt{3}})\). This leads to a choice of \(\eta\in (0, \frac14)\)
    such that \(\frac{5}{6\sqrt3}\eta<\frac{\varepsilon}4\). This choice fixes the constants 
    \(M_\eta\) and \(C_\eta\) in Lemma~\ref{lem: sharpness occupancy deficit} and the constant
    \(C\) in Lemma~\ref{lem: sharpness error control} is an absolute constant. Let \(M\)
    be sufficiently large that \eqref{eq: sharpness population constant} holds for all \(m\ge M\).
    We then choose \(M_\varepsilon \ge \max\set{M, M_\eta}\) and \(C_\varepsilon \ge \max\set{12, C_\eta}\) such that
    \begin{equation}
        \label{eq: sharpness choice of constants} 
        \tfrac1{\sqrt{M_\varepsilon}}{\max\set{\tfrac{5}{6\sqrt{3}}, C}} \le \tfrac{\varepsilon}4
        \qquad \text{and} \qquad
        \tfrac{C}{\sqrt{C_\varepsilon}} \le \tfrac{\varepsilon}4.
    \end{equation}
    Note that the choice of \(C_\varepsilon\ge 12\) is needed for Lemma~\ref{lem: sharpness error control}.
    For a given dimension \(m \ge M_\varepsilon\) we use the canonical domain and model space we
    introduced in Remark~\ref{rem: sharpness construction}. This leaves the arbitrary choice
    of \(\delta \in (0, \frac14]\) and \(n\ge C_\varepsilon m t\) with \(t=\ln(2\frac{m+1}{\delta})\).
    Now that we have fixed all constants, we may combine the results of the previous steps.
    For this we intersect the high \((1-\delta)\)-probability event of Lemma~\ref{lem: sharpness error control} with the
    small \(2\delta\)-probability event of Lemma~\ref{lem: sharpness occupancy deficit}. By a union bound of their
    complements, this intersection has probability at least \(\delta\). On this intersection we have
    \begin{align*}
        \lebconst{1}{\linProj_{\mu_n}} - \lebconst{1}{\linProj_{\mu}}
        \overset{\eqref{eq: sharpness empirical lower bound}}&\ge m(\sqrt{m}-1)
        \max_{1\le j\le m}\bigl(\E{q_j}-q_j(\Gram^{-1})_{jj}\bigr)
        \\
        \overset{\eqref{eq: sharpness, fluctuation decomposition}}&\ge m(\sqrt{m}-1)
        \Bigl(
            \tfrac56\max_j (\E{q_j}-q_j)-\abs{\massRemainder}-\max_j\abs{\quadraticRemainder_j}
        \Bigr)
        \\
        \overset{\text{Lem.~\ref{lem: sharpness error control}}}&\ge m(\sqrt{m}-1)
        \Bigl(
            \tfrac56\max_j (\E{q_j}-q_j)-C\Bigl(\tfrac1m\sqrt{\tfrac{t}{n}}+\tfrac{t}{n}\Bigr)
        \Bigr)
        \\
        \overset{\text{Lem.~\ref{lem: sharpness occupancy deficit}}}&\ge m(\sqrt{m}-1)
        \Bigl(
            \tfrac56(1-\eta)\sqrt{\tfrac{t}{3mn}}-C\Bigl(\tfrac1m\sqrt{\tfrac{t}{n}}+\tfrac{t}{n}\Bigr)
        \Bigr)
        \\
        &= m\sqrt{\tfrac{t}{n}}\bigl(1- \tfrac1{\sqrt{m}}\bigr)\Bigl(
            \tfrac{5}{6\sqrt3}(1-\eta)-C\Bigl(\tfrac1{\sqrt{m}}+\sqrt{\tfrac{mt}{n}}\Bigr)
        \Bigr)
        \\
        &\ge
        m\sqrt{\tfrac{t}{n}}\bigl(1- \tfrac1{\sqrt{M_\varepsilon}}\bigr)\Bigl(
            \tfrac{5}{6\sqrt3}(1-\eta)-C\Bigl(\tfrac1{\sqrt{M_\varepsilon}}+\sqrt{\tfrac1{C_\varepsilon}}\Bigr)
        \Bigr)
        \\
        &\ge
        m\sqrt{\tfrac{t}{n}}\Bigl(\bigl(1- \underbrace{\tfrac1{\sqrt{M_\varepsilon}}\bigr)
            \tfrac{5}{6\sqrt3}}_{\le \frac\varepsilon4}
            -\underbrace{\tfrac{5}{6\sqrt3}\eta}_{\le \frac\varepsilon4}
            -\underbrace{\tfrac{C}{\sqrt{M_\varepsilon}}}_{\le \frac{\varepsilon}4}
            -\underbrace{\tfrac{C}{\sqrt{C_\varepsilon}}}_{\le \frac{\varepsilon}4\mathrlap{\quad \eqref{eq: sharpness choice of constants}}}
        \Bigr)
        \\
        &\ge m\sqrt{\tfrac{t}{n}}\bigl(\tfrac{5}{6\sqrt3}-\varepsilon\bigr).
    \end{align*}
    By definition of \(t= \ln(2\frac{m+1}{\delta})\) this is exactly the claimed lower bound.
\end{steps}

	\bibliography{references}

\end{document}